\documentclass{mcom-l}

\usepackage{amssymb}
\usepackage{graphicx}

\newtheorem{theorem}{Theorem}[section]
\newtheorem{lemma}[theorem]{Lemma}
\newtheorem{proposition}[theorem]{Proposition}
\theoremstyle{definition}

\theoremstyle{remark}
\newtheorem{remark}[theorem]{Remark}
\numberwithin{equation}{section}

\newcommand{\eps}{\varepsilon}

\newcommand{\bx}{{\bf x}}

\newcommand{\pe}{\psi_\eps}
\newcommand{\dpe}{\dot{\psi}_\eps}

\begin{document}

\title[Symmetric and Asymptotic-Preserving EWI for NLSW]{A Symmetric and Asymptotic-Preserving Exponential Wave Integrator for the Nonlinear Schr{\"o}dinger Equation with Wave Operator}

\author{Weizhu Bao}
\address{Department of Mathematics, National University of Singapore, Singapore 119076, Singapore}
\email{matbaowz@nus.edu.sg}
%\thanks{}

%    author two information
\author{Caoyi Liu}
\address{Department of Mathematics, National University of Singapore, Singapore 119076, Singapore}
\email{e1353374@u.nus.edu}



\date{}

\dedicatory{}

%    Abstract is required.
\begin{abstract}
We propose and analyze a symmetric and asymptotic-preserving exponential wave integrator (sAP-EWI) for the nonlinear
Schr\"odinger equation (NLS) with wave operator (NLSW) involving a dimensionless parameter
$\varepsilon\in(0,1]$. As $\eps \to 0^+$, the NLSW converges to the standard NLS. In the regime $0 < \eps \ll 1$, the solution of the NLSW is perturbed by the wave operator and contains rapid oscillations with $\mathcal O(\eps^2)$-wavelength in time at amplitudes dependent on the initial data with a parameter $\alpha>-2$. This poses significant difficulties in designing uniformly accurate schemes with respect to $\eps$. By adapting a novel slow-fast characteristic decomposition of the NLSW, we establish uniform error bounds for the sAP-EWI at
$\mathcal O(\tau^2)$, $\mathcal O(\tau^{4/(4-\alpha)})$ and $\mathcal O(\tau^{1 + \alpha/2})$ for well-prepared initial data  with $\alpha\ge2$, ill-prepared initial data with $0\le \alpha <2$ and singular initial data with $-2<\alpha<0$, respectively, with $\tau>0$ time step size. In addition, by applying the convergence of the NLSW to the NLS, we rigorously analyze the asymptotic-preserving property of the sAP-EWI and show that as $\eps \to 0^+$, it converges to a symmetric exponential wave integrator (sEWI) for the NLS. Numerical results are reported to confirm the theoretical analysis and demonstrate the good long-time performance of the scheme.
\end{abstract}

\maketitle


\section{Introduction}\label{sec:intro}
Consider the dimensionless nonlinear Schr\"odinger equation with wave operator (NLSW) in $d$ dimensions ($d = 3,2,1$) as \cite{BaoCai2012FDTD,BaoCai2014EWI,BaoDongXin2010,BergeColin1995,ColinFabrie1998,machihara2002nonrelativistic}
\begin{subequations}\label{NLSW}
\begin{align}
&i \partial_t \pe(\bx,t) - \varepsilon^2 \partial_{tt} \pe(\bx,t)+ \Delta \pe(\bx,t) + f(|\pe(\bx,t)|^2)\pe(\bx,t)=0, \quad t>0, \label{NLSW_eq}\\
&\pe(\bx,0)= \psi_0(\bx),\qquad \partial_t \pe(\bx,0)=\psi_1^\eps(\bx), \qquad \bx \in\mathbb{R}^d, \label{NLSW_ini}
\end{align}
\end{subequations}
where $\bx\in\mathbb{R}^d$ is the spatial variable, $t$ is the time, $\pe:=\pe(\bx,t)$ is a complex-valued function, $0 < \eps \le 1$ is a dimensionless parameter, $f:[0,+\infty) \to \mathbb{R}$ is a real-valued function independent of $\eps$, and $\psi_0(\bx)$ and $\psi^\eps_1(\bx)$ are two given complex-valued initial data. In this paper, we consider $\psi_0(\bx)$ independent of $\eps$.

The NLSW arises from the nonrelativistic limit of the nonlinear Klein-Gordon equation \cite{BaoLiu2026,baoLZ2024convergence,machihara2002nonrelativistic,schoene1979nonrelativistic} and has wide physical applications, including the Langmuir wave envelope approximation
in plasma physics \cite{BergeColin1995,ColinFabrie1998}, and the modulated planar pulse approximation of the sine--Gordon equation for light bullets \cite{BaoDongXin2010,Xin2000}. The NLSW \eqref{NLSW} conserves the following two quantities, i.e. the mass
\begin{align}
M(t):= & \int_{\mathbb{R}^d} |\pe(\bx,t)|^2 d \bx-2\eps^2 \int_{\mathbb{R}^d} \mathrm{Im}\Big( \overline{\pe(\bx,t)} \partial_t \pe(\bx,t) \Big) d\bx  \notag \\
\equiv & \int_{\mathbb{R}^d} |\psi_0(\bx)|^2 d \bx-2\eps^2 \int_{\mathbb{R}^d} \mathrm{Im}\Big( \overline{\psi_0(\bx)} \psi^\eps_1(\bx) \Big) d\bx = M(0), \qquad t \ge 0, \label{mass}
\end{align}
and the energy
\begin{align}
E(t):= & \int_{\mathbb{R}^d} \eps^2 |\partial_t \pe(\bx,t)|^2 + |\nabla \pe(\bx,t)|^2 - F(|\pe(\bx,t)|^2) d\bx \notag \\
\equiv & \int_{\mathbb{R}^d} \eps^2 |\psi_1^\eps(\bx)|^2 + |\nabla \psi_0(\bx)|^2 - F(|\psi_0(\bx)|^2) d\bx = E(0), \qquad t \ge 0, \label{energy}
\end{align}
where $\overline{z}$ and Im($z$) denote the conjugate and imaginary part of $z$, respectively, and $F$ is the primitive function of $f$ defined as
\begin{align}
    F(\rho) = \int_0^\rho f(\theta) d\theta, \qquad \rho \ge0. \label{Function_F}
\end{align}

In the limit regime of the NLSW \eqref{NLSW}, i.e. when $\varepsilon\to0^+$, the equation collapses to the standard nonlinear Schr\"odinger equation (NLS) \cite{BergeColin1995,machihara2002nonrelativistic,schoene1979nonrelativistic,Tsutsumi1984}
\begin{subequations}\label{NLS}
\begin{align}
&i \partial_t \psi(\bx,t)+ \Delta \psi(\bx,t)+ f(|\psi(\bx,t)|^2) \psi(\bx,t) =0, \qquad \bx \in \mathbb{R}^d, \qquad t >0, \\
& \psi(\bx,0)= \psi_0(\bx), \qquad \bx \in \mathbb{R}^d.
\end{align}
\end{subequations}
In particular, it is proved in \cite{BergeColin1995} that if the nonlinearity satisfies
\begin{align*}
| \partial^k f(\rho)| \le K \rho ^{\sigma - k}, \quad \rho\ge0, \qquad \text{for some $K>0$ and $\sigma \ge 1$}, \qquad k = 0,1,2,
\end{align*}
then for any initial data $(\psi_0,\psi^\eps_1) \in H^2 \times H^2$ with $\left\| \psi^\eps_1 \right\|_{H^2} $ uniformly bounded w.r.t. $\eps$, there exists a constant $T>0$ independent of $\eps$ such that the solutions $\pe$ of NLSW \eqref{NLSW} and $\psi$ of NLS \eqref{NLS} exist on $[0,T]$ \cite{machihara2002nonrelativistic,schoene1979nonrelativistic,Tsutsumi1984}, and the following convergence rate can be established \cite{BaoCai2012FDTD,BergeColin1995}
\begin{align}
\left\| \pe - \psi \right\|_{L^\infty([0,T];H^2)} \le C \eps^2. \label{PDE_convergence}
\end{align}

When $0 < \eps \ll 1$, the solution of the NLSW \eqref{NLSW} differs from that of the limiting NLS \eqref{NLS} by a rapidly oscillatory component with $\mathcal O(\eps^2)$-wavelength in time. The amplitudes of the oscillation depend on the compatibility of the initial velocity $\psi^\eps_1(\bx)$ with $\partial_t\psi(\bx,0)$. More precisely, we write $\psi^\eps_1$ as 
\begin{align}
    \psi^\eps_1(\bx) = i\big( \Delta \psi_0(\bx) + f(|\psi_0(\bx)|^2) \psi_0(\bx) \big) + \eps^\alpha w(\bx), \quad \bx \in \mathbb{R}^d,  \label{initial_data}
\end{align}
where $\alpha > -2$ and  $w(\bx) = \mathcal{O}(1)$ is independent of $\eps$. Then we have the asymptotic expansion for the solution $\pe$ of NLSW \eqref{NLSW} as \cite{BaoCai2012FDTD,BaoCai2014EWI}
\begin{align}
\pe(\bx,t) = & \psi(\bx,t) + \eps^2 \left\{ \text{terms without oscillation} \right\} + \eps^{2 + \min\{\alpha,2\}} \phi(\bx,t/\eps^2) \nonumber\\
& + \text{higher order terms with oscillation}, \qquad \bx \in \mathbb{R}^d, \qquad t \ge0,
\label{pext}
\end{align}
where $\psi(\bx,t)$ is the solution of the NLS \eqref{NLS}.

Based on the above result \eqref{pext}, the initial data can be formally classified into three categories:

(i) Well-prepared initial data, i.e. $\alpha \ge2$. In this case, the leading oscillation in the solution is generated by the wave operator, i.e. $\eps^2 \partial_{tt} \pe(\bx,t)$ in the equation \eqref{NLSW}. In addition, under sufficient regularity assumptions on the initial data and nonlinearity, $\pe(\bx,t)$, $\partial_{t} \pe(\bx,t)$ and $\partial_{tt} \pe(\bx,t)$ are uniformly bounded w.r.t $\eps$, i.e.
\begin{equation*}
\|\pe(\cdot,t)\|_{H^1}+\|\partial_{t}\pe(\cdot,t)\|_{H^1}+\|\partial_{tt}\pe(\cdot,t)\|_{H^1}\lesssim 1, \qquad 0\le t \le T.
\end{equation*}    
    
(ii) Ill-prepared initial data, i.e. $0\le\alpha <2$. In this case, the leading oscillation arises from the incompatibility of the initial velocity \eqref{initial_data}, and one has
\begin{equation*}
\|\pe(\cdot,t)\|_{H^1}+\|\partial_{t}\pe(\cdot,t)\|_{H^1}\lesssim 1, \quad \|\partial_{tt}\pe(\cdot,t)\|_{H^1}\lesssim \eps^{\alpha-2}, \qquad 0\le t \le T.
\end{equation*}    

(iii) Singular initial data, i.e. $-2<\alpha <0$. In this case, substituting \eqref{initial_data} into \eqref{energy}, we notice that, when $-1\le \alpha <0$, it is singular initial data with uniformly bounded energy, whereas it is called highly singular initial data when $-2< \alpha <-1$. In addition, one has $\pe(\bx,t)$ uniformly bounded w.r.t $\eps$, i.e.
\begin{equation*}
\|\pe(\cdot,t)\|_{H^1}\lesssim 1, \ \|\partial_{t}\pe(\cdot,t)\|_{H^1}\lesssim \eps^\alpha, \ \|\partial_{tt}\pe(\cdot,t)\|_{H^1}\lesssim \eps^{\alpha-2}, \quad 0\le t \le T.
\end{equation*}

Various numerical methods were developed for the NLSW in the literature. Conservative finite difference time domain (FDTD) methods were studied early in \cite{ColinFabrie1998,GuoLiang1983,WangZhang2006},
and uniform error estimates for conservative Crank--Nicolson and semi-implicit finite difference schemes were established in
\cite{BaoCai2012FDTD}. In \cite{BaoCai2014EWI}, an exponential wave integrator sine-pseudospectral (EWI-SP) method was proposed and proved to achieve spectral
accuracy in space and optimal uniform accuracy in time at the order $\mathcal{O}(\tau^2)$ for well-prepared initial data and $\mathcal{O}(\tau^{4/(4-\alpha)})$ for ill-prepared initial data. Later, Zhao \cite{Zhao2017} introduced a combination of multiscale time integrator and two-scale formulation and established the uniformly second-order
accuracy in time for a generic case $0 \le \alpha \le 2$ in \eqref{initial_data}. Very recently, improved Lawson-type and energy-preserving EWIs were developed in \cite{LiChen2024,LiQin2025}. A uniformly accurate nested Picard integrator was subsequently proposed in \cite{cai2024uniformPicard}. In addition, several numerical schemes were also analyzed for the long-time dynamics of the NLSW, including EWIs \cite{feng2023longtimeEWI} and time splitting Fourier pseudospectral (TSFP) method \cite{Li2024}. To the best of our knowledge, error analysis for singular initial data with \(-2<\alpha<0\) is still open.

The purpose of this paper is to construct and analyze a symmetric and asymptotic-preserving exponential wave integrator (sAP-EWI) for the NLSW \eqref{NLSW} by introducing a novel slow-fast characteristic decomposition that separates the leading-order term converging to the limiting NLS equation from the small-amplitude and oscillatory component. Based on this decomposition, we show the well-posedness of the proposed numerical method and establish uniform 
error bounds for the NLSW \eqref{NLSW} under well-prepared, ill-prepared and singular initial data, respectively.
For well-prepared initial data, i.e. $\alpha \ge 2$ in \eqref{initial_data}, the proposed method is proved to be uniformly second-order accurate in time at $\mathcal O(\tau^2)$ with $\tau>0$ the time step size. For ill-prepared initial data with $0 \le \alpha <2$, we establish two independent error bounds in $H^2$-norm at $\mathcal O(\tau^2 / \eps^{2-\alpha})$ and $\mathcal O(\tau^2 + \eps^2)$, which yields a uniform convergence rate at $\mathcal O(\tau^{4/(4-\alpha)})$ with respect to $\eps \in (0,1]$. And for singular initial data with $-2 < \alpha <0$, we obtain two error bounds at $\mathcal O(\tau^2 / \eps^{2-\alpha})$ and $\mathcal O(\tau^2 + \eps^{2+\alpha})$, which implies a uniform estimate at $\mathcal O(\tau^{1+\alpha/2})$. Finally, we rigorously analyze the asymptotic-preserving (AP) property of this method and demonstrate that, as $\eps \to 0^+$, it converges to the corresponding symmetric exponential wave integrator for the limiting NLS \eqref{NLS} at the rate $\mathcal O(\eps^{2+ \min\{\alpha,0\}})$. For further discussions of AP methodologies and the preservation of asymptotic limits at the discrete level, we refer to \cite{BaumstarkFaouSchratz2018,Degond2013AP,Jin1999AP} and the references therein.

The rest of the paper is organized as follows. In Section~\ref{sec:scheme}, we propose the sAP-EWI  and introduce the slow-fast characteristic decomposition of the NLSW. The asymptotic behavior of this scheme is also formally analyzed. Our main results for different cases of initial data are established in Section~\ref{sec:analysis} and the rigorous asymptotic estimates are presented in Section~\ref{sec:AP}. Extensive numerical results are reported in Section~\ref{sec:numerics} to confirm the theoretical analysis and demonstrate the good long-time performance of our scheme. Finally, some conclusions are drawn in Section~\ref{sec:conclusion}. Throughout this paper, we adopt the standard Sobolev spaces and their corresponding norms \cite{adams2003sobolev}, and use $A\lesssim B$ to represent that there exists a generic constant $C>0$ independent of $\varepsilon$ and $\tau$, such that $|A|\leq CB$.

%-----------------------------------------------------

\section{A symmetric and asymptotic-preserving EWI}\label{sec:scheme}
In this section, we present a symmetric and asymptotic-preserving exponential wave integrator (sAP-EWI) for the NLSW \eqref{NLSW}. For simplicity of notation, we write $\pe(t) = \pe(\bx,t)$ and $\partial_t \pe(t) = \partial_t \pe(\bx,t)$ for short. Let $\tau = \Delta t >0$ be the time step size, and denote time levels by $t_n = n \tau$ for $ n =0,1,\ldots$\,.

%-------------------------------
\subsection{The sAP-EWI}
We define $\Psi_\eps(\bx,t)=(\pe(\bx,t), \partial_t \pe(\bx,t))^T \in \mathbb{C}^2$ and then the NLSW \eqref{NLSW} can be written equivalently as
\begin{subequations}
\begin{align}
& \partial_t \Psi_\eps(\bx,t) = E_\eps \Psi_\eps(\bx,t) +\frac{1}{\eps^2}  \begin{pmatrix}
  0 \\
  f(|\pe(\bx,t)|^2)\pe(\bx,t)
\end{pmatrix}, \quad \bx \in \mathbb{R}^d, \quad  t >0, \\
& \Psi_\eps(\bx,0) = (\psi_0(\bx),\psi^\eps_1(\bx))^T, \qquad \bx \in \mathbb{R}^d,
\end{align}\label{V_eq}
\end{subequations}
where
\begin{align}
E_\eps:= \begin{pmatrix}
 0 & I \\
  \frac{\Delta}{\eps^2} & \frac{i}{\eps^2} I
\end{pmatrix}, \quad \text{with $I$ denoting the identity operator}.
\end{align}
By Duhamel's principle, the exact solution $\Psi_\eps(t):=\Psi_\eps(\bx,t)$ of \eqref{V_eq} satisfies for $\zeta \in \mathbb{R}$ and $n \ge 0$,
\begin{align}
    \Psi_\eps(t_n + \zeta) = e^{\zeta E_\eps} \Psi_\eps(t_n) + \int_0^\zeta \frac{e^{(\zeta -s) E_\eps}}{\eps^2} \begin{pmatrix}
  0 \\
   f(|\pe(t_n + s)|^2)\pe(t_n + s)
\end{pmatrix} ds. \label{exact1}
 \end{align}
According to the construction in \cite{baowang2024explicit,feng2025explicit}, multiplying $e^{-\zeta E_\eps}$ on both sides of \eqref{exact1}, we obtain
\begin{align}
e^{-\zeta E_\eps} \Psi_\eps(t_n + \zeta) =  \Psi_\eps(t_n) + \int_0^\zeta \frac{e^{-s E_\eps}}{\eps^2} \begin{pmatrix}
  0 \\
   f(|\pe(t_n + s)|^2) \pe(t_n + s)
\end{pmatrix} ds.  \label{exact2}
\end{align}
Taking $\zeta = \tau$ and $\zeta = -\tau$ in \eqref{exact2}, respectively, and subtracting the first equation from the second one, we get for $n \ge 1$,
\begin{align}\label{exact_2step}
\Psi_\eps(t_{n+1}) =  e^{2\tau E_\eps} \Psi_\eps(t_{n-1})  +  \int_{-\tau}^\tau \frac{e^{(\tau-s) E_\eps}}{\eps^2} \begin{pmatrix}
  0 \\
  f(|\pe(t_n + s)|^2) \pe(t_n + s)
\end{pmatrix} ds. 
\end{align}
Then approximating the integral by Gautschi's type quadrature \cite{gautschi1961numerical,hairer2006geometric,HairerLubichWanner2006}, i.e.
\begin{align*}
& \int_{-\tau}^\tau \frac{e^{-s E_\eps}}{\eps^2} \begin{pmatrix}
  0 \\
   f(|\pe(t_n + s)|^2) \pe(t_n + s)
\end{pmatrix} ds \\
& \approx \frac{1}{\eps^2} 
\int_{-\tau}^\tau e^{-s E_\eps}  ds \begin{pmatrix}
0 \\
f(|\pe(t_n)|^2) \pe(t_n) 
\end{pmatrix} \\
&  \quad + \frac{1}{2 \tau \eps^2} 
\int_{-\tau}^\tau s e^{-s E_\eps}  ds \begin{pmatrix}
0 \\
f(|\pe(t_{n+1})|^2) \pe(t_{n+1}) - f(|\pe(t_{n-1})|^2) \pe(t_{n-1})
\end{pmatrix},
\end{align*}
and computing exactly the formula for each component of $\Psi_\eps(t_{n+1})$, we obtain the corresponding two-step method:
\begin{align*}
& \pe(t_{n+1} ) \approx a( 2\tau) \pe(t_{n-1})
+\varepsilon^2 b( 2\tau )\partial_t \pe(t_{n-1}) +  C_\eps g(\pe(t_n)) + D_\eps \delta_\tau^c g(\pe(t_n)),\\
& \partial_t \pe(t_{n+1}) \approx a'( 2\tau) \pe(t_{n-1})
+\varepsilon^2 b'( 2\tau )\partial_t \pe(t_{n-1}) + \dot{C}_\eps g(\pe(t_n)) + \dot{D}_\eps \delta_\tau^c g(\pe(t_n)) ,
\end{align*}
where for convenience, we write
\begin{equation} \label{g}
\begin{aligned}
g(v):=f(|v|^2) v, \quad   \delta_\tau^c g(\pe(t_n)) := \frac{1}{2\tau} \Big( g(\pe(t_{n+1})) - g(\pe(t_{n-1})) \Big), \quad n \ge 1,
\end{aligned}
\end{equation}
and the coefficients are defined as
\begin{equation}
\label{Coeff1}
\left\{
\begin{aligned}
& \Lambda_\eps = (I - 4 \eps^2\Delta)^{1/2}, \quad && L_\varepsilon^\pm =  \frac{I\pm \Lambda_\eps}{2\varepsilon^2} ,\\
&a(t)=\frac{L_\varepsilon^+e^{\mathrm{i}tL_\varepsilon^-}
-L_\varepsilon^-e^{\mathrm{i}tL_\varepsilon^+}}
{L_\varepsilon^+-L_\varepsilon^-}, \quad &&  b(t)  =\frac{\mathrm{i}
\left(e^{\mathrm{i}tL_\varepsilon^+}
- e^{\mathrm{i}tL_\varepsilon^-}\right)}
{\varepsilon^2(L_\varepsilon^--L_\varepsilon^+)},\\
& a'(t) =
\frac{\mathrm{i}L_\varepsilon^+L_\varepsilon^-}
     {L_\varepsilon^+-L_\varepsilon^-}
\left(
e^{\mathrm{i}tL_\varepsilon^-}
-e^{\mathrm{i}tL_\varepsilon^+}
\right), \quad && b'(t) =
\frac{
L_\varepsilon^+e^{\mathrm{i}tL_\varepsilon^+}
-L_\varepsilon^-e^{\mathrm{i}tL_\varepsilon^-}
}{
\varepsilon^2
\left(L_\varepsilon^+-L_\varepsilon^-\right)
},\\
& C_\eps
=\int_{-\tau}^{\tau}b(\tau-\theta )\,d \theta, \quad
&& D_\eps =\int_{-\tau}^{\tau} \theta \,b(\tau-\theta )\,d \theta, \\
& \dot{C}_\eps =\int_{-\tau}^{\tau}b'(\tau-\theta) d \theta, \quad
&&  \dot{D}_\eps
=\int_{-\tau}^{\tau}\theta \,b'(\tau-\theta) d \theta.
\end{aligned}\right.
\end{equation}
For the first step, we can similarly use the following approximation:
\begin{align*}
& \pe(t_1) \approx a(\tau) \pe(0) + \eps^2 b(\tau) \partial_t \pe(0) + c_\eps g(\pe(0)), \\
& \partial_t \pe(t_1) \approx a'(\tau) \pe(0) + \eps^2 b'(\tau) \partial_t \pe(0) + \dot{c}_\eps g(\pe(0)),
\end{align*}
where
\begin{equation}\label{Coeff2}
c_\eps := \int_0^\tau b(\tau -\theta) d \theta, \qquad \dot{c}_\eps  := \int_0^\tau b'(\tau-\theta) d \theta.
\end{equation}
Let $\pe^n$ and $\dot{\psi}_\eps^n$ be the numerical approximations of $\pe(t_n)$ and $\partial_t \pe(t_n)$, respectively, for $n \ge 0$. Then we obtain the symmetric and asymptotic-preserving exponential wave integrator (sAP-EWI) as
\begin{equation}
\begin{aligned}
& \pe^{n+1} = {}a( 2\tau) \pe^{n-1}
+\varepsilon^2 b( 2\tau ) \dpe^{n-1} + C_\eps g^n + D_\eps \delta_\tau^c g^n,\qquad n \ge 1, \\
& \dpe^{n+1} = a'( 2\tau) \pe^{n-1}
+\varepsilon^2 b'( 2\tau )\dpe^{n-1} + \dot{C}_\eps g^n + \dot{D}_\eps \delta_\tau^c g^n, \\
& \pe^1 = a(\tau) \pe^0 + \eps^2 b(\tau) \dpe^0 + c_\eps g^0,\quad \dpe^1 = a'(\tau) \pe^0 + \eps^2 b'(\tau) \dpe^0 + \dot{c}_\eps g^0, \\
& \pe^0 = \psi_0(\bx), \qquad \dpe^0 = \psi^\eps_1(\bx),
\end{aligned}
\label{isAP-EWI}
\end{equation}
where $g^n:= f(|\pe^n|^2) \pe^n$ ($n \ge 0$) and $\delta_\tau^c g^n:=\frac{1}{2 \tau} \big( g^{n+1} - g^{n-1} \big)$ $(n \ge 1)$.

\begin{remark}
The solution $\pe^{n+1}$ of \eqref{isAP-EWI} is obtained by the Picard iteration with the initial guess $\pe^{n+1,(0)} = \pe^n$.
% i.e.
%\begin{equation}
%\begin{aligned}
%& v^{n+1,(k+1)} := a( 2\tau)v^{n-1}
%+\varepsilon^2 b( 2\tau ) \dot v^{n-1} + C_\eps g^n + D_\eps  \frac{g(v^{n+1,(k)}) - g^{n-1}}{2 \tau}, \\
%& v^{n+1} := \lim_{k \to \infty} v^{n+1,(k)}.
%\end{aligned}\label{Picard}
%\end{equation}
The well-posedness of \eqref{isAP-EWI} and the uniform boundedness of $\pe^{n+1}$ will be established  in Section~\ref{sec:analysis}.
\end{remark}

%--------------------------

\subsection{Symmetric and asymptotic-preserving property}
In this subsection, we demonstrate that the sAP-EWI \eqref{isAP-EWI} is symmetric and asymptotically converges to a symmetric EWI for the NLS \eqref{NLS}.

\begin{proposition}
The two-step scheme \eqref{isAP-EWI} is symmetric in the sense of \cite[Definition~2.1]{feng2025explicit}.
\end{proposition}
\begin{proof}
Denote $\Psi_\eps^{n}=(\pe^n,\dpe^n)^T$ $(n \ge 0)$ and 
\begin{align*}
& \mathcal A_\eps(t)  = e^{t E_\eps} = 
\begin{pmatrix}
a(t) & \eps^2 b(t) \\
a'(t) & \eps^2 b'(t) 
\end{pmatrix}, \\
& \mathcal C_{\eps,\tau} = \int_{-\tau}^\tau \mathcal A_\eps(\tau-s) ds, \qquad \mathcal D_{\eps,\tau} = \int_{-\tau}^\tau s \mathcal A_\eps(\tau-s) ds.
\end{align*}
Then the scheme \eqref{isAP-EWI} can be written equivalently as 
\begin{align*}
\Psi_\eps^{n+1} = \mathcal A_\eps(2\tau) \Psi_\eps^{n-1} + \mathcal C_{\eps,\tau} 
\begin{pmatrix}
0 \\
 \frac{1}{\eps^2 }g^n 
\end{pmatrix} 
+ \mathcal D_{\eps,\tau}
\begin{pmatrix}
0 \\
\frac{1}{\eps^2} \delta_\tau^c g^n 
\end{pmatrix} ,\qquad n \ge 1.
\end{align*}
Multiplying $\mathcal A_\eps(-2\tau)$ on both sides of the above equation, and noting
\begin{align*}
\mathcal A_\eps(-t) = \mathcal A_\eps(t)^{-1},\qquad \mathcal C_{\eps,-\tau} = - \mathcal A_\eps(-2 \tau) \mathcal C_{\eps,\tau}, \qquad  \mathcal D_{\eps,-\tau} = - \mathcal A_\eps(-2\tau) \mathcal D_{\eps,\tau},
\end{align*}
we obtain with $\delta_{-\tau} ^c g^n := - \frac{1}{2\tau} \big(g^{n-1} - g^{n+1} \big) = \delta_\tau^c g^n$ that
\begin{align*}
\Psi_\eps^{n-1} = \mathcal A_\eps(-2\tau) \Psi_\eps^{n+1} + \mathcal C_{\eps, - \tau} 
\begin{pmatrix}
0 \\
 \frac{1}{\eps^2 }g^n 
\end{pmatrix} 
+ \mathcal D_{\eps, - \tau}
\begin{pmatrix}
0 \\
\frac{1}{\eps^2} \delta_{-\tau}^c g^n 
\end{pmatrix}.
\end{align*}
According to \cite[Definition~2.1]{feng2025explicit}, the scheme is symmetric.
\end{proof}

Then we formally show the asymptotic-preserving property of the sAP-EWI \eqref{isAP-EWI}. For this purpose, we first present a symmetric scheme for the NLS \eqref{NLS}. Denote $\psi^n$ the numerical approximation of $\psi(t_n)$ $(n\ge0)$ to the NLS. Similar to the construction of sAP-EWI \eqref{isAP-EWI}, we can derive a symmetric exponential wave integrator (sEWI) for the NLS \eqref{NLS} with details omitted here:
\begin{equation}\label{AP}
\begin{aligned} 
& \psi^{n+1} = e^{2i\tau\Delta} \psi^{n-1} + C_0 g(\psi^n)  + D_0 \frac{g(\psi^{n+1}) - g(\psi^{n-1})}{2\tau}, \qquad n \ge 1,\\
& \psi^1 = e^{i\tau\Delta} \psi^{0} + c_0 g(\psi^0), \qquad \psi^0 = \psi_0,
\end{aligned}
\end{equation}
where the coefficients are defined as
\begin{equation}\label{Coeff_psi}
 c_0 = i \int_{0}^\tau  e^{i(\tau - \theta) \Delta} d\theta ,  \quad C_0 = i \int_{-\tau}^\tau  e^{i(\tau - \theta) \Delta} d\theta , \quad  D_0 = i \int_{-\tau}^\tau \theta e^{i(\tau - \theta) \Delta} d\theta .
\end{equation}

Then we introduce a slow-fast decomposition of the NLSW \eqref{NLSW} and define two characteristic variables $\psi_\pm(t):= \psi_\pm(\bx,t)$ as
\begin{align}
\psi_-(t) = \frac{i L_\eps^+ \pe(t) - \partial_t \pe(t)}{i (L_\eps^+ - L_\eps^-)}, \quad \psi_+ (t) = \frac{\partial_t \pe(t) - i L_\eps^- \pe(t) }{i (L_\eps^+ - L_\eps^-)}, \quad t \ge 0. \label{twobranch}
\end{align}
After simple computation, we have
\begin{align}
\pe(\bx,t) = \psi_-(\bx,t) + \psi_+(\bx,t), \quad \partial_t \pe(\bx,t) = i L_\eps^- \psi_-(\bx,t) + i L_\eps^+ \psi_+(\bx,t). \label{v_z_exact}
\end{align}
And the NLSW \eqref{NLSW} can be written equivalently as 
\begin{align}
&\partial_t \psi_- - i L_\eps^- \psi_- - i \Lambda_\eps^{-1} g(\pe) =0, \qquad \psi_- (0) = \frac{  i L_\eps^+ \psi_0- \psi^\eps_1 }{i(L_\eps^+ - L_\eps^-)}, \qquad \bx \in \mathbb{R}^d, \label{z_}\\
&\partial_t \psi_+ - i L_\eps^+ \psi_+ + i \Lambda_\eps^{-1} g(\pe) =0,\qquad \psi_+ (0) = \frac{\psi^\eps_1 - i L_\eps^- \psi_0}{i(L_\eps^+ - L_\eps^-)} .
\label{z+}
\end{align}

Let $\psi_\pm^n$ denote the numerical approximation of $\psi_\pm(t_n)$. Then the sAP-EWI \eqref{isAP-EWI} is equivalent to the following symmetric EWI for $\psi_\pm(t)$, i.e.
\begin{align} 
& \pe^n = \psi_-^n + \psi_+^n,\qquad \dpe^n = i L_\eps^- \psi_-^n + i L_\eps^+ \psi_+^n,  \qquad n \ge 0, \label{v_z_scheme} \\
& \psi_\pm^{n+1} = e^{2i\tau L_\eps^\pm} \psi_\pm^{n-1} + C_\pm g^n + D_\pm \delta_\tau^c g^n, \qquad \psi_\pm^{1} = e^{i\tau L_\eps^\pm} \psi_\pm(0) + c_\pm g^0, \label{z_scheme}
\end{align}
where the coefficients are defined as
\begin{equation}\left\{
\begin{aligned}
& K_{\pm}(t) = \mp i e^{itL_\eps^\pm} \Lambda_\eps^{-1}, \qquad && c_\pm = \int_0^\tau K_\pm(\tau -s ) d s,\\
& C_\pm = \int_{-\tau}^\tau K_\pm(\tau -s ) d s, \qquad && D_\pm = \int_{-\tau}^\tau s K_\pm(\tau -s ) d s.
\end{aligned}\right. \label{Coeff_z}
\end{equation} 

Thus according to estimates for $c_+$, $C_+$ and $D_+$ in Lemma~\ref{lemma:coeffi}, and noting that as $\eps \to 0^+$, we formally observe
\begin{align*}
\Lambda_\eps  \to \ I, \qquad L_\eps^- = \frac{2 \Delta}{I+ \Lambda_\eps} \to \ \Delta, \qquad K_-(t) \to \ i e^{it \Delta}.
\end{align*}
Thus the schemes \eqref{z_scheme} and \eqref{isAP-EWI} formally reduce to
\begin{align*}
\psi_-^n \  \to  \ \psi^n, \qquad \psi_+^n  \  \to  \ 0, \qquad \Rightarrow \quad \pe^n = \psi_-^n + \psi^n_+ \ \to \ \psi^n,
\end{align*}
where $\psi^n$ is the numerical solution by \eqref{AP} for the NLS \eqref{NLS}.
Rigorous analysis of asymptotic estimates will be established in Theorem~\ref{theorem:AP} in Section~\ref{sec:AP}.

%=====================================
\section{Uniformly accurate and optimal error bounds}\label{sec:analysis}
In this section, we establish uniformly accurate error bounds for the sAP-EWI \eqref{isAP-EWI} under well-prepared initial data, ill-prepared initial data and singular initial data, respectively.

\subsection{Main results}
According to the asymptotic expansion \eqref{initial_data} in Section~\ref{sec:intro}, we make the assumption (A) on the initial data of the NLSW \eqref{NLSW}:
\begin{align*}
\text{(A)} \qquad \psi_0 \in H^{m_0 +4}(\mathbb{R}^d), \qquad \left\| w \right\|_{H^{m_0 + 2}} \lesssim 1 \qquad \text{for some $m_0 \ge 2$}.
\end{align*}
Under the assumption (A), we can verify that for sufficiently smooth nonlinearity $f$, $(\psi_0,\psi^\eps_1) \in H^{m_0 + 4}(\mathbb{R}^d) \times H^{m_0 +2}(\mathbb{R}^d)$ and $\left\| \psi_1^\eps \right\|_{H^{m_0 + 2}}\lesssim \eps^{\min\{\alpha,0\}}$.

Let $0 < T <T^*$ with $T^*$ the maximum common existence time of the solution $\pe(t):=\pe(\bx,t)$ of the NLSW 
\eqref{NLSW} and the solution $\psi(t):=\psi(\bx,t)$ of the NLS \eqref{NLS}. We further make the following assumptions
for $\alpha\ge0$
\begin{align*}
 \text{(B)} \qquad 
\left\| \pe \right\|_{L^\infty([0,T];H^{m_0 + 2})} +  
\left\| \partial_t \pe \right\|_{L^\infty([0,T];H^{m_0 + 2})} + 
\left\| \psi \right\|_{L^\infty([0,T];H^{m_0 + 4})} \lesssim 1, 
\end{align*}
and respectively, for $-2<\alpha<0$
\begin{align*}
\text{(C)} \qquad  \left\| \pe \right\|_{L^\infty([0,T];H^{m_0 + 2})} + \eps^{-\alpha} \left\| \partial_t \pe \right\|_{L^\infty([0,T];H^{m_0 + 2})} + \left\| \psi \right\|_{L^\infty([0,T];H^{m_0 + 4})} \lesssim 1.
\end{align*}
We introduce the following notations
\begin{align*}
& M_0:=\sup_{0 < \eps \le 1} \big\{ \left\| \pe \right\|_{L^\infty([0,T];H^{m_0 + 2})}, \eps^{-\min\{0,\alpha\}}
 \left\| \partial_t \pe \right\|_{L^\infty([0,T];H^{m_0 + 2})} \big\}, \\
& M_1 := \max \big\{ M_0 , 
\left\| \psi \right\|_{L^\infty([0,T];H^{m_0 +4 })} \big\},
\end{align*}
and define error functions for $n \ge 0$ as
\begin{align}
e^n(\bx)= \pe(\bx,t_n) - \pe^n(\bx), \quad \dot{e}^n(\bx) =\partial_t \pe(\bx,t_n) - \dpe^n(\bx), \qquad \bx \in \mathbb{R}^d,
\end{align}
where $\pe^n(\bx)$ and $\dpe^n(\bx)$ are numerical solutions from the sAP-EWI \eqref{isAP-EWI}. Then we have the following error estimates.

\begin{theorem}[Well-prepared initial data]
Suppose $f \in C^k([0,+\infty))$ $(k \ge 4)$, under assumptions (A) and (B), there exists a constant $\tau_1 >0$ independent of $\eps$ such that for any $0 < \eps \le 1$, when $0 < \tau \le \tau_1$, we have for $\alpha \ge 2$,
\begin{align}
& \left\| e^n \right\|_{H^2} + \varepsilon^2 \left\| \dot{e}^n \right\|_{H^1} \lesssim \tau^2, \label{thm1err} \\
& \left\| \pe^n \right\|_{H^2} \le  1 + M_1 , \qquad \left\| \dpe^n \right\|_{H^1} \le \displaystyle \frac{1}{ \varepsilon^2}(1 + M_1 ) ,\qquad 0 \le n \le \displaystyle \frac{T}{\tau}. \label{thm1bound}
\end{align}
\label{theorem:well}
\end{theorem}

Similarly, we have results for the ill-prepared and singular initial data cases.
\begin{theorem}[Ill-prepared initial data]
Suppose $f \in C^k([0,+\infty))$ $(k \ge 6)$, under assumptions (A) and (B), there exists a constant $\tau_2 >0$ independent of $\eps$ such that for any $0 < \eps \le 1$, when $0 < \tau \le \tau_2$, we have for $0 \le \alpha < 2$,
\begin{align}
& \left\| e^n \right\|_{H^2} + \varepsilon^2 \left\| \dot{e}^n \right\|_{H^1} \lesssim \frac{\tau^2}{\eps^{2-\alpha}},  \quad \left\| e^n \right\|_{H^2} + \varepsilon^2 \left\| \dot{e}^n \right\|_{H^1} \lesssim \tau^2 + \eps^2, \label{thm2err} \\
& \left\| \pe^n \right\|_{H^2} \le  1 + M_1 , \qquad \left\| \dpe^n \right\|_{H^1} \le \displaystyle \frac{1}{ \varepsilon^2}(1 + M_1 ) ,\qquad 0 \le n \le \displaystyle \frac{T}{\tau}. \label{thm2bound}
\end{align}
Thus by taking the minimum of the two error bounds in \eqref{thm2err} and then taking the maximum for $\eps \in (0,1]$, we obtain a uniform error estimate w.r.t. $\eps \in (0,1]$,
\begin{equation}\label{thm2err_uniform} 
\left\| e^n \right\|_{H^2} + \varepsilon^2 \left\| \dot{e}^n \right\|_{H^1} \lesssim \tau^2 +  \max_{0 < \eps \le 1} \min \Big\{\frac{\tau^2}{\eps^{2-\alpha}}, \eps^2 \Big\} \lesssim \tau^{\frac{4}{4-\alpha}},\quad 0 \le n \le \frac{T}{\tau}.     
\end{equation}
\label{theorem:ill}
\end{theorem}

\begin{theorem}[Singular initial data]
Suppose $f \in C^k([0,+\infty))$ $(k \ge 6)$, under assumptions (A) and (C), there exists a constant $\tau_3 >0$ independent of $\eps$ such that for any $0 < \eps \le 1$, when $0 < \tau \le \tau_3$, we have for $-2 <\alpha < 0 $,
\begin{align}
& \left\| e^n \right\|_{H^2} + \varepsilon^2 \left\| \dot{e}^n \right\|_{H^1} \lesssim \frac{\tau^2}{\eps^{2-\alpha}},  \quad \left\| e^n \right\|_{H^2} + \varepsilon^2 \left\| \dot{e}^n \right\|_{H^1} \lesssim \tau^2 + \eps^{2+\alpha}, \label{thm3err} \\
& \left\| \pe^n \right\|_{H^2} \le  1 + M_1 , \qquad \left\| \dpe^n \right\|_{H^1} \le \displaystyle \frac{1}{ \varepsilon^2}(1 + M_1 ),\qquad 0 \le n \le \displaystyle \frac{T}{\tau}. \label{thm3bound}
\end{align}
Thus by taking the minimum of the two error bounds in \eqref{thm3err} and then taking the maximum for $\eps \in (0,1]$, we obtain a uniform error estimate w.r.t. $\eps \in (0,1]$,
\begin{equation}\label{thm3err_uniform}
\left\| e^n \right\|_{H^2} + \varepsilon^2 \left\| \dot{e}^n \right\|_{H^1} \lesssim \tau^2 +  \max_{0 < \eps \le 1} \min \Big\{\frac{\tau^2}{\eps^{2-\alpha}}, \eps^{2+\alpha} \Big\} \lesssim \tau^{1+\frac{\alpha}{2}},\quad 0 \le n \le  \frac{T}{\tau}.
\end{equation}
\label{theorem:singular}
\end{theorem}

\subsection{Some preliminary lemmas}

Before convergence analysis, we first review and introduce some lemmas for preparation. According to \cite{BaoCai2014EWI}, we require some regularity of the nonlinearity.
\begin{lemma}
For $\phi(\bx) \in H^m(\mathbb{R}^d)$ and $f \in C^k([0,+\infty))$ $(m, k \ge 2)$, we have
\begin{align*}
 f(|\phi|^2)\phi \in H^{m^*}, \ \text{with} \ \left\| f(|\phi|^2)\phi \right\|_{H^{m^*}} \le C \left(\left\| \phi \right\|_{H^{m^*}}\right)  \left\| \phi \right\|_{H^{m^*}}, \quad m^* : = \min\{m,k \}.
\end{align*}
\label{lemma:g}
\end{lemma}
And we have the following estimates for the coefficients in \eqref{Coeff1}, \eqref{Coeff_z} and \eqref{Coeff_psi}.
\begin{lemma}
For $0 < \eps \le 1$, $\tau > 0$ and $q \ge 0$, we have
\begin{align*}
&\left\| \Lambda_\eps^{-1} u \right\|_{H^q} \le \left\|  u \right\|_{H^q}, \qquad   \left\| c_+ u \right\|_{H^q} \le 2 \eps^2 \left\| u \right\|_{H^q}, \\
&\left\| C_+ u \right\|_{H^q} \le 2 \eps^2 \left\| u \right\|_{H^q} , \qquad \left\| D_+ u \right\|_{H^q} \le  4 \tau \eps^2 \left\| u \right\|_{H^q},
\end{align*}
and the following asymptotic estimates
\begin{align*}
& \left\| \big( \Lambda_\eps^{-1} - I \big) u \right\|_{H^q} \lesssim \eps^2 \left\| u \right\|_{H^{q+2}}, && 
\left\| \big( L_\eps^{-1} - \Delta \big) u \right\|_{H^q} \lesssim \eps^2 \left\| u \right\|_{H^{q+4}},\\
& \left\| \big( e^{i\tau L_\eps^-} - e^{i\tau\Delta}\big) u \right\|_{H^q} \lesssim \tau \eps^2 \left\| u \right\|_{H^{q+4}}, && \left\| \big( C_- - C_0 \big) u \right\|_{H^q} \lesssim \tau \eps^2 \left\| u \right\|_{H^{q+4}},\\
& \left\| \big( c_- - c_0 \big) u \right\|_{H^q} \lesssim \tau \eps^2 \left\| u \right\|_{H^{q+4}}, &&  \left\| \big( D_- - D_0 \big) u \right\|_{H^q} \lesssim \tau^2 \eps^2 \left\| u \right\|_{H^{q+4}}.
\end{align*}
\label{lemma:coeffi}
\end{lemma}
Define error functions for $\psi_\pm$ as
\begin{align}
\mathcal{E}^n = \left\| e^n_- \right\|_{H^2}+ \left\| e^n_+ \right\|_{H^2}, \quad \text{with} \quad 
e^n_\pm(\bx) := \psi_\pm(\bx,t_n) - \psi_\pm^n(\bx), \qquad n \ge 0. \label{Err_twobranches}
\end{align}
Then after simple computations, we have
\begin{equation}\label{relation1}
\begin{aligned}
& e^n(\bx) = e_-^n(\bx) + e_+^n(\bx), \qquad \left\| e^n \right\|_{H^2} \le \left\| e^n_-\right\|_{H^2} + \left\| e^n_+ \right\|_{H^2}, \\
& \dot e^n(\bx) = i L_\eps^- e^n_-(\bx) + i L_\eps^+ e^n_+(\bx), \qquad \left\| \dot e^n \right\|_{H^1} \lesssim  \frac{1}{\eps^2}  \big( \left\| e^n_-\right\|_{H^2} + \left\| e^n_+ \right\|_{H^2} \big),
\end{aligned}
\end{equation}
which implies
\begin{align}
\left\| e^n\right\|_{H^2} + \eps^2  \left\| \dot{e}^n \right\|_{H^1} \lesssim \left\| e^n_-\right\|_{H^2} + \left\| e^n_+ \right\|_{H^2} = \mathcal{E}^n, \qquad n \ge 0. \label{error_relationship}
\end{align}
Thus we only need to prove \eqref{thm1err}, \eqref{thm2err} and \eqref{thm3err} with $\left\| e^n \right\|_{H^2} + \eps^2 \left\| \dot e^n \right\|_{H^1}$ replaced by $\mathcal{E}^n$.

In the following, we shall frequently use the bilinear estimate \cite{adams2003sobolev}
\begin{align}
\left\| z w \right\|_{H^s} \lesssim \left\| z \right\|_{H^s} \left\| w \right\|_{H^s} ,\qquad s > d/2, \label{bilinear_estimate}
\end{align}
and Sobolev embedding theorem $H^2(\mathbb R^d) \hookrightarrow L^{\infty}(\mathbb R^d) \cap W^{1,4}(\mathbb R^d)$ $(d = 3,2,1)$ \cite{adams2003sobolev}
\begin{equation}\label{Sobolev_embedding}
\left\| w \right\|_{L^{\infty}} \lesssim \left\| w \right\|_{H^2}, \qquad \left\| w \right\|_{W^{1,4}} \lesssim \left\| w \right\|_{H^2}. 
\end{equation}

%==============================================================
\subsection{Proof of Theorem~\ref{theorem:well} for well-prepared initial data.}
Under conditions of Theorem~\ref{theorem:well}, recalling Lemma~\ref{lemma:g}, we have with details omitted here \cite{BaoCai2014EWI},
\begin{equation}\label{estimate_well}
\begin{aligned}
& \left\| \partial_{tt} \pe \right\|_{L^\infty([0,T];H^{m_0})} \lesssim 1, \qquad \left\| g(\pe) \right\|_{L^\infty([0,T];H^{4})} \lesssim 1,  \\
& \left\| \partial_{t} g(\pe) \right\|_{L^\infty([0,T];H^{3})} \lesssim 1, \qquad \left\| \partial_{tt} g(\pe) \right\|_{L^\infty([0,T];H^{2})} \lesssim 1,
\end{aligned}
\end{equation}
which will be subsequently used in the following proof.

\begin{proof}[Proof of Theorem~\ref{theorem:well}] The proof will be split into three main steps: (i) analysis of local truncation errors, (ii) well-posedness and uniform boundedness of $\pe^{n+1}$, and (iii) global error estimates.

\medskip
\noindent\textbf{Step 1
(Local truncation error).}
We begin with estimating the local errors of the two-step method \eqref{isAP-EWI}. Define error functions for $\bx \in \mathbb{R}^d$,
\begin{equation}\label{Local1}
\begin{aligned}
\xi^n(\bx) = & \pe(t_{n+1}) - \Big[ a(2\tau) \pe(t_{n-1}) + \eps^2 b(2 \tau) \partial_t \pe(t_{n-1})  \\
& + C_\eps g(\pe(t_n)) + D_\eps \frac{g(\pe(t_{n+1})) - g(\pe(t_{n-1}))}{2\tau}\Big],\quad  n \ge 1, \\
\dot \xi^n(\bx) = & \partial_t \pe(t_{n+1}) - \Big[ a'(2\tau) \pe(t_{n-1}) + \eps^2 b'(2 \tau) \partial_t \pe(t_{n-1})  \\
& + \dot{C}_\eps g(\pe(t_n)) + \dot{D}_\eps \frac{g(\pe(t_{n+1})) - g(\pe(t_{n-1}))}{2\tau}\Big], \\
\xi^0(\bx) = & \pe(t_{1}) - \Big[ a(\tau) \pe(0) + \eps^2 b( \tau) \partial_t \pe(0) + c_\eps g(\pe(0)) \Big],\\
\dot \xi^0(\bx) = & \partial_t \pe(t_{1}) - \Big[ a'(\tau) \pe(0) + \eps^2 b'( \tau) \partial_t \pe(0) + \dot{c}_\eps g(\pe(0)) \Big],
\end{aligned}
\end{equation}
and the corresponding slow and fast characteristic branches, i.e.
\begin{align*}
 \xi^n_-(\bx) = \frac{i L_\eps^+ \xi^n(\bx) - \dot \xi^n(\bx)}{i (L_\eps^+ - L_\eps^-)}, \quad \xi^n_+(\bx) = \frac{\dot \xi^n(\bx) - i L_\eps^- \xi^n(\bx) }{i (L_\eps^+ - L_\eps^-)},  \quad n \ge 0,
\end{align*}
which are exactly the local errors of $\psi_\pm^n$ \eqref{z_scheme} and satisfy
\begin{equation}
\begin{aligned}
& \left\| \xi^n_-\right\|_{H^{2}} = \left\| \big( 2i \Lambda_\eps \big)^{-1} \Big[ i(I + \Lambda_\eps) \xi^n - 2 \eps^2 \dot{\xi}^n\Big] \right\|_{H^{2}} \le \left\| \xi^n \right\|_{H^{2}} + \eps^2 \left\| \dot{\xi}^n \right\|_{H^{2}} , \\
& \left\| \xi^n_+  \right\|_{H^{2}} = \left\| (2i \Lambda_\eps \big)^{-1} \Big[ 2 \eps^2 \dot{\xi}^n - i(I - \Lambda_\eps) \xi^n \Big] \right\|_{H^{2}} \le \left\| \xi^n \right\|_{H^{2}} + \eps^2 \left\| \dot{\xi}^n \right\|_{H^{2}}.
\end{aligned}\label{local_error_relation}
\end{equation}
Then we have the following local error estimates.
\begin{proposition}[Local errors] Under the assumptions of Theorem~\ref{theorem:well}, we have
\begin{align}
\left\| \xi^0 \right\|_{H^{2}} + \eps^2 \left\| \dot \xi^0 \right\|_{H^{2}} \lesssim \tau^2,  \quad \left\| \xi^n \right\|_{H^{2}} + \eps^2 \left\| \dot \xi^n \right\|_{H^{2}} \lesssim \tau^3, \quad n \ge 1 . \label{localerror} \end{align}
Then by noting \eqref{local_error_relation}, we get
\begin{align}
\left\| \xi^0_\pm \right\|_{H^{2}}  \lesssim \tau^2,  \qquad \left\| \xi^n_\pm \right\|_{H^{2}} \lesssim \tau^3, \qquad n \ge 1. \label{local_branches_est}
\end{align} \label{Proposition_local}
\end{proposition}
\begin{proof}
Substituting the exact solution \eqref{exact_2step} into \eqref{Local1} and recalling \eqref{Coeff1}, after some simple computations, we have
\begin{align*}
\xi^n(\bx) = &  \int_{-\tau}^\tau b(\tau-\theta) \Big[ g( \pe(t_n +\theta) ) - g(\pe(t_n)) -\theta  \partial_t g(\pe(t_n)) \Big] d \theta \\
& + \int_{-\tau}^\tau \theta b(\tau -\theta)  d \theta \Big[ \partial_t g(\pe(t_n)) - \frac{g(\pe(t_{n+1}) ) - g(\pe(t_{n-1})) }{2 \tau} \Big], \qquad n \ge 1.
\end{align*}
Recalling \eqref{estimate_well} and noting $\left\| b(t) \right\|_{H^q \hookrightarrow H^q} \le 2$ $(\forall t \in \mathbb{R})$, we apply Taylor's expansion
\begin{align*}
\left\| \xi^n \right\|_{H^{2}} \lesssim  \tau^3 \left\| \partial_{tt} g(\pe) \right\|_{L^{\infty}([0,T];H^{2})} \lesssim \tau^3, \qquad n \ge 1.
\end{align*}
Similarly, recalling \eqref{Coeff1} and \eqref{Coeff2}, and noting $ \eps^2 \left\| b'(t) \right\|_{H^q \hookrightarrow H^q} \lesssim 1$ $(\forall t \in \mathbb{R})$, we can prove the estimate \eqref{localerror} with details omitted here for brevity.
\end{proof}

Applying Duhamel's principle to \eqref{z_} and \eqref{z+} and subtracting the exact solutions from \eqref{z_scheme}, we obtain
\begin{align}
e_\pm^0(\bx) = 0, \qquad e_\pm^1(\bx) = \xi_\pm^0(\bx), \qquad \bx\in \mathbb{R}^d. \label{first_step_z_error}
\end{align}
According to Proposition~\ref{Proposition_local}, we have
\begin{align*}
\mathcal{E}^0 =0, \qquad \mathcal{E}^1  = \left\| \xi^0_-\right\|_{H^{2}} + \left\| \xi_+^0 \right\|_{H^{2}}  \lesssim \tau^2,
\end{align*}
which implies by \eqref{error_relationship} and triangle inequality that, for $\tau$ sufficiently small,
\begin{align*}
& \left\| e^1 \right\|_{H^{2}} + \eps^2 
\left\| \dot{e}^1 \right\|_{H^{1}} \lesssim \mathcal{E}^1 \lesssim \tau^2, \qquad 
\left\| \pe^1 \right\|_{H^{2}} \le \left\| e^1 \right\|_{H^{2}}  + \left\| \pe(t_1) \right\|_{H^{2}} \le 1 + M_1, \\
& \eps^2 
\left\| \dpe^1 \right\|_{H^{1}} \le  \eps^2 \left\| \dot e^1 \right\|_{H^{1}} + \eps^2 \left\| \partial_t \pe(t_1) \right\|_{H^{1}} \le 1 + M_1.
\end{align*}
Therefore, \eqref{thm1err}-\eqref{thm1bound} hold for $n=0,1$. In order to prove Theorem~\ref{theorem:well} by mathematical induction, we make the following assumption:

\medskip
\noindent\textbf{Induction assumption:} Assume there exists a constant $\tilde \tau > 0$ independent of $\eps$, such that for $0 < \tau \le \tilde{\tau}$, \eqref{thm1err}-\eqref{thm1bound} are valid for $n = 0,1,\ldots,m$, with $\left\| e^n \right\|_{H^{2}} + \eps^2 \left\| \dot e^n \right\|_{H^{1 }}$ replaced by $\mathcal{E}^n$.

Then we are going to prove the case $n = m+1$ ($ m \ge 1$).

\medskip
\noindent\textbf{Step 2 (Well-posedness and uniform boundedness of $\pe^{m+1}$).}
We first recall the standard local Lipschitz estimate of the nonlinearity $g$.

\begin{proposition}[Stability]
Suppose $f \in C^k([0,+\infty))$ $(k \ge 3)$. For any $v,w \in H^{2}(\mathbb{R}^d)$, we have 
\begin{align}
\left\| g(v) - g(w) \right\|_{H^{2}} \le C(\left\| v \right\|_{H^{2}},\left\| w \right\|_{H^{2}})\left\| v -w \right\|_{H^{2}}. \label{stability_g}
\end{align}
\label{Proposition_stability}
\end{proposition}
\begin{proof}
Let $dg(\cdot)[\cdot]$ be the G\^ateaux derivative defined as
\begin{align*}
dg(v)[z]:= \lim_{h \to 0} \frac{g(v + hz) - g(v)}{h}, \qquad h \in \mathbb R.
\end{align*}
A direct computation gives
\begin{align}\label{G_derivative}
dg(v)[z] = \Big( f(|v|^2) + f'(|v|^2) |v|^2 \Big) z + f'(|v|^2) v^2 \overline{z}.
\end{align}
Since $f \in C^k([0,+\infty))$ ($k \ge 3$), we apply bilinear estimate \eqref{bilinear_estimate} and Sobolev embedding theorem \eqref{Sobolev_embedding}, and obtain for $\rho:=|v|^2$ that
\begin{align*}
 \left\| f^{(k)}(\rho) \right\|_{L^\infty} & \le \max_{[0,\left\| \rho \right\|_{L^\infty}]} |f^{(k)}(x)| \le C(\left\| \rho \right\|_{H^2}), \qquad k = 0,\ldots,3, \\
\left\| \nabla f(\rho) \right\|_{L^4} &  = \left\| f'(\rho) \nabla \rho \right\|_{L^4} \le \left\| f'(\rho) \right\|_{L^\infty} \left\| \nabla \rho \right\|_{L^4} \le C(\left\| \rho \right\|_{H^2}),\\
\left\| \Delta f(\rho) \right\|_{L^2} & \le \left\| f'(\rho) \Delta \rho \right\|_{L^2} + \left\| f''(\rho) \nabla \rho \cdot \nabla \rho \right\|_{L^2} \\
& \le \left\| f'(\rho) \right\|_{L^\infty} \left\| \Delta \rho \right\|_{L^2} + \left\| f''(\rho) \right\|_{L^\infty} \left\| \nabla \rho \right\|_{L^4}^2 \le C(\left\| \rho \right\|_{H^2}),
\end{align*}
which implies by $\left\| \rho \right\|_{H^2} \lesssim \left\| v \right\|_{H^2}^2$ that,
\begin{align*}
\left\| f(\rho) z \right\|_{H^2} \le & \left\|  f(\rho) z\right\|_{L^2} +    \left\| \nabla \big( f(\rho) z \big) \right\|_{L^2} +  \left\| \Delta \big(  f(\rho) z \big) \right\|_{L^2}\\
\le&  \left\| f(\rho) \right\|_{L^\infty} \left\| z \right\|_{L^2} + \left\| f(\rho) \right\|_{L^\infty} \left\| \nabla z \right\|_{L^2} + \left\| \nabla f(\rho) \right\|_{L^4} \left\| z \right\|_{L^4} \\
& + 
 \left\| f(\rho) \right\|_{L^\infty} \left\| \Delta z \right\|_{L^2} + 2
  \left\| \nabla f(\rho) \right\|_{L^4} \left\| \nabla z \right\|_{L^4} +
   \left\| \Delta f(\rho) \right\|_{L^2} \left\|  z \right\|_{L^\infty} \\
\le & C(\left\| v\right\|_{H^2})  \left\| z\right\|_{H^2}.
\end{align*}
Similarly, we shall obtain the estimate for $dg(v)[z]$ in \eqref{G_derivative}:
\begin{align*}
\left\| dg(v)[z] \right\|_{H^2} \le C(\left\| v \right\|_{H^2}) \left\| z \right\|_{H^2}, \qquad \forall v,z \in H^2(\mathbb R^d).
\end{align*}
Thus denote $v_\theta = w + \theta (v-w)$ ($0 \le \theta \le 1$). We get $\left\| v_\theta \right\|_{H^2} \le \left\| v \right\|_{H^2} +  \left\| w \right\|_{H^2}$ and 
\begin{align*}
&\left\| g(v) - g(w) \right\|_{H^2} \le  \int_0^1 \left\| dg(v_\theta) [v-w] \right\|_{H^2} d\theta  \le C(\left\| v\right\|_{H^2},\left\| w\right\|_{H^2}) \left\| v - w \right\|_{H^2}.
\end{align*}
The proof is completed.
\end{proof}
Then we analyze the well-posedness problem. Define the operator $\Phi_m(z)$ as 
\begin{align}
\Phi_m(z) = a(2\tau) \pe^{m-1} + \eps^2 b(2 \tau) \dpe^{m-1} + C_\eps g^m + D_\eps \frac{g(z) - g^{m-1}}{2 \tau}. \label{Picard_operator}
\end{align}
Noting $\left\| D_\eps \right\|_{H^q \hookrightarrow H^q} \le 2 \tau^2$ and \eqref{stability_g}, we know, for any $\left\| z \right\|_{H^2}, \left\| w \right\|_{H^2} \le 1 +M_1$,
\begin{align}
\left\| \Phi_m(z) - \Phi_m(w) \right\|_{H^2} & = \left\| \frac{1}{2\tau} D_\eps \big( g(z) - g(w) \big) \right\|_{H^2}  \le  C(M_1) \tau \left\| z -w\right\|_{H^2}. \label{Est_Phi_m}
\end{align}
Then the Picard iteration for \eqref{isAP-EWI} can be written as
\begin{align}
\pe^{m+1,(0)} = \pe^m, \qquad \pe^{m+1,(k+1)} = \Phi_m(\pe^{m+1,(k)}), \qquad k \ge 0. \label{Picard}
\end{align}

\begin{proposition}[Well-posedness and uniform boundedness of $\pe^{m+1}$]
Under the induction assumption and the same conditions of Theorem~\ref{theorem:well}, there exists a constant $\tilde \tau_1>0$ independent of $\varepsilon$ such that, for
$0<\tau \leq \tilde\tau_1$, the Picard iteration \eqref{Picard} admits a unique solution $\pe^{m+1}$ in $\{u \in H^2(\mathbb R^d): \left\| u \right\|_{H^2} \le 1 + M_1 \}$, i.e.
\begin{equation}
 \|\pe^{m+1}\|_{H^2}\leq 1 + M_1. \label{uniform_bound_newv}
\end{equation}
\label{Proposition_newv}
\end{proposition}
\begin{proof}
Define the residual $\rho_m = \left\| \pe(t_{m+1}) - \Phi_m \big( \pe(t_{m+1}) \big)\right\|_{H^2}$.
%\begin{align*}
%\rho_m = \left\| \pe(t_{m+1}) - \Phi_m \big( \pe(t_{m+1}) \big)\right\|_{H^2}.
%\end{align*}
Plugging the exact flow \eqref{exact_2step} into $\rho_m$ and noting the linear error relationship 
\begin{align*}
a(2\tau)e^{m-1}+\varepsilon^2b(2\tau)\dot e^{m-1}
 = e^{2 i\tau L_\varepsilon^-}e_-^{m-1}
  + e^{2 i\tau L_\varepsilon^+}e_+^{m-1},
\end{align*}
we obtain from Proposition~\ref{Proposition_local} and~\ref{Proposition_stability} and the induction assumption that
\begin{align}
\rho_m  \le & \left\| a(2\tau) e^{m-1}+\varepsilon^2 b(2\tau)\dot e^{m-1} \right\|_{H^2} + \left\| \xi^m \right\|_{H^2}  \notag \\
& + \left\| C_\eps \big( g(\pe(t_m)) - g^m \big) \right\|_{H^2} +  \frac{1}{2 \tau} \left\| D_\eps \Big( g^{m-1} - g(\pe(t_{m-1})) \Big)\right\|_{H^2}
 \notag\\
\le & \mathcal E^{m-1}+ C(M_1) \tau ( \mathcal E^{m-1} + \mathcal E^m)+ \tilde C(M_1) \tau^3
 \le C_0 \tau^2,
 \label{est_rho_m}
\end{align}
where $C_0>0$ is a constant independent of $\eps$ and $\tau$.
For the initial guess $\pe^{m+1,(0)}$, we have the estimate
\begin{align}
\left\| \pe^{m+1,(0)} - \pe(t_{m+1}) \right\|_{H^2} & = \left\| \pe^{m} - \pe(t_{m+1}) \right\|_{H^2} \notag \\
& \le \left\| \pe^{m} - \pe(t_m) \right\|_{H^2} +\left\| \pe(t_m) - \pe(t_{m+1}) \right\|_{H^2} \notag\\
& \le \mathcal{E}^m + \tau \left\| \partial_t \pe \right\|_{L^\infty([0,T];H^2)} \le (C_0  + M_1) \tau. \label{intial_guess_estimate}
\end{align}
Therefore, let $K:= \max\{ 2C_0,2 C(M_1) (C_0 + M_1) \}$ and consider the closed ball centered at $\pe(t_{m+1})$ as
\begin{equation*}
\mathcal B_m := \left\{u\in H^2(\mathbb R^d):
 \|u-\pe(t_{m+1})\|_{H^2}\leq K\tau^2 
 \right\}.
\end{equation*}
Choose $0 < \tilde \tau_1 < \min\{ \frac{1}{2C(M_1)}, \frac{1}{2\sqrt{K}} \}$ independent of $\eps$ such that, when $0 < \tau \le \tilde \tau_1$, we have $\mathcal B_m \subseteq \{u:\|u\|_{H^2}\leq 1 + M_1\} $, i.e.
\begin{align*}
\left\| u \right\|_{H^2} \le \left\| u - \pe(t_{m+1}) \right\|_{H^2} + \left\| \pe(t_{m+1}) \right\|_{H^2} \le K \tau^2 + M_1 \le 1 + M_1, \quad \forall u \in \mathcal B_m.
\end{align*}
And recalling \eqref{Est_Phi_m} and \eqref{est_rho_m}, we get for $\forall u\in\mathcal B_m$,
\begin{align}
& \|\Phi_m(u)-\pe(t_{m+1})\|_{H^2} \notag \\
& \leq \left\| \Phi_m(u)- \Phi_m(\pe(t_{m+1})) \right\|_{H^2} + \left\| \Phi_m(\pe(t_{m+1}))  - \pe(t_{m+1})\right\|_{H^2} \notag \\
&\leq C(M_1)\tau\|u-\pe(t_{m+1})\|_{H^2}+\rho_m  \le C(M_1) K \tau^3 + C_0 \tau^2  \le K \tau^2, \label{Phim_ball}
\end{align}
i.e. $\Phi_m$ maps $\mathcal{B}_m$ into itself.
In addition, noting the estimate \eqref{intial_guess_estimate}, we obtain by \eqref{Est_Phi_m} and the induction assumption that,
\begin{align}
& \left\| \pe^{m+1,(1)} - \pe(t_{m+1}) \right\|_{H^2} = \left\| \Phi_m(\pe^m) - \pe(t_{m+1}) \right\|_{H^2} \notag \\
& \le \left\| \Phi_m(\pe^m) - \Phi_m(\pe(t_{m+1})) \right\|_{H^2} + \left\|  \Phi_m(\pe(t_{m+1}))  - \pe(t_{m+1}) \right\|_{H^2} \notag \\
& \le C(M_1)\tau \left\| \pe^m - \pe(t_{m+1}) \right\|_{H^2} + \rho_m \notag \\
& \le C(M_1) (C_0 + M_1) \tau^2 + C_0 \tau^2 \le K \tau^2. \label{first_iteration_ball}
\end{align}
Thus when $0 < \tau \le \tilde \tau_1$, the first iteration $\pe^{m+1,(1)}$ enters $\mathcal B_m$. The Picard operator $\Phi_m$ maps $\mathcal B_m$ into itself and is a contraction \eqref{Est_Phi_m} there. The Banach fixed-point theorem \cite{adams2003sobolev} gives the existence and uniqueness of $\pe^{m+1}$ in $\mathcal B_m$, and
\eqref{uniform_bound_newv} follows from
$\mathcal B_m\subseteq  \{u:\|u\|_{H^2}\leq 1 + M_1\}$.
\end{proof}

\medskip
\noindent\textbf{Step 3 (Global error estimate).}
Define errors from the nonlinear terms as
\begin{equation*}
\eta^n (\bx) = g(\pe(t_n))-g(\pe^n), \qquad n \ge 0.
\end{equation*}
Under the induction assumption, noting Proposition~\ref{Proposition_stability} and~\ref{Proposition_newv}, we have
\begin{align} \label{global_est1}
\left\| \eta^n \right\|_{H^2} \le C(M_1) \left\| e^n \right\|_{H^2}, \qquad 0 \le n \le m + 1.
\end{align}
Applying Duhamel's principle to \eqref{z_}-\eqref{z+} and subtracting the exact flow from the numerical flow \eqref{z_scheme}, we obtain the following error equation for $n \ge1$,
\begin{equation}
e_\pm^{n+1}(\bx)
 = e^{2 i\tau L_\varepsilon^\pm}e_\pm^{n-1}(\bx)
 +C_\pm\eta^n(\bx)
 +D_\pm\frac{\eta^{n+1}(\bx)-\eta^{n-1}(\bx)}{2\tau}
 +\xi_\pm^n (\bx).
 \label{error_equation_z}
\end{equation}
Recalling Proposition~\ref{Proposition_local}, \eqref{Coeff_z}, \eqref{error_relationship} and \eqref{global_est1}, we obtain
\begin{align*}
\mathcal{E}^{n+1}  - \mathcal{E}^{n-1} & \le  \sum_{\sigma = \pm } \left\| C_\sigma \eta^n \right\|_{H^2} + \left\| D_\sigma \frac{\eta^{n+1} - \eta^{n-1}}{2\tau} \right\|_{H^2} + \left\| \xi_\sigma^n  \right\|_{H^2} \notag \\
& \lesssim \tau \Big( \left\| e^{n-1} \right\|_{H^2}  + \left\| e^n \right\|_{H^2} + \left\| e^{n+1} \right\|_{H^2} \Big) + \tau^3, \notag \\
& \lesssim \tau \big( \mathcal{E}^{n-1} + \mathcal{E}^{n} + \mathcal{E}^{n+1} \big) + \tau^3, \qquad 1 \le n \le m.
\end{align*}
Thus there exists an $\eps$-independent constant $\tilde{\tau}_2 > 0$ such that when $0 < \tau \le \tilde{\tau}_2$,
\begin{align}
\mathcal{E}^{n+1} - \mathcal{E}^{n-1}  \lesssim \tau \big( \mathcal{E}^{n-1} + \mathcal{E}^{n}  \big) + \tau^3, \qquad 1 \le n \le m. \label{global_est2}
\end{align}
Summing \eqref{global_est2} separately over odd and even indices, applying the discrete Gronwall's inequality with $\mathcal{E}^0=0$ and $\mathcal{E}^1 \lesssim \tau^2$, and noting \eqref{error_relationship}, we obtain
%\begin{align*}
%& \mathcal{E}^{m+1} - \mathcal{E}^0  \lesssim \tau^2 + \tau \sum_{n = 0}^m \mathcal{E}^n, \qquad \text{$m$ odd},\\
%& \mathcal{E}^{m+1} - \mathcal{E}^1  \lesssim \tau^2 + \tau \sum_{n = 0}^m \mathcal{E}^n, \qquad \text{$m$ even}.
%\end{align*}
\begin{align*}
\mathcal{E}^{m+1} \lesssim \tau^2, \qquad \text{i.e. $\left\| e^{m+1} \right\|_{H^2} + \eps^2 \left\| \dot e^{m+1} \right\|_{H^1} \lesssim \mathcal{E}^{m+1} \lesssim \tau^2 $}.
\end{align*}
By triangle inequality, we know there exists a constant $\tilde \tau_3>0$ independent of $\eps$ such that when $0 < \tau \le \tilde \tau_3$
\begin{align*}
\left\| \dpe^{m+1} \right\|_{H^1} \le \left\| \dot e^{m+1} \right\|_{H^1 } + \left\| \partial_t \pe(t_{m+1}) \right\|_{H^1} \le \frac{1 + M_1}{\eps^2}.
\end{align*}
Thus combined with Proposition~\ref{Proposition_newv}, \eqref{thm1err}-\eqref{thm1bound} hold for $n = m+1$, and the proof is completed by taking $\tau_1 = \min\{\tilde{\tau}, \tilde{\tau}_1, \tilde{\tau}_2, \tilde{\tau}_3 \}$.
\end{proof}

%==============================================================
\subsection{Proof of Theorem~\ref{theorem:ill} for ill-prepared initial data.}
In this subsection, we prove the case $0 \le \alpha < 2$. Under the conditions of Theorem~\ref{theorem:ill}, we have \cite{BaoCai2014EWI} 
\begin{equation}\label{estimate_ill}
\begin{aligned}
& \left\| \partial_{tt} \pe \right\|_{L^\infty([0,T];H^{m_0})} \lesssim \eps^{\alpha-2}, \quad \left\| g(\pe) \right\|_{L^\infty([0,T];H^{4})} \lesssim 1, \\
& \left\| \partial_{t} g(\pe) \right\|_{L^\infty([0,T];H^{4})} \lesssim 1,\quad \left\| \partial_{tt} g(\pe) \right\|_{L^\infty([0,T];H^{2})} \lesssim \eps^{\alpha-2},
\end{aligned}
\end{equation}
which will be subsequently used in the following analysis.

In order to prove Theorem~\ref{theorem:ill}, we shall apply the slow-fast decomposition of NLSW introduced in Section~\ref{sec:scheme}. We establish the following asymptotic behaviors of the exact slow and fast characteristic components.
\begin{lemma}
Suppose $f \in C^k([0,+\infty))$ $(k \ge 4)$, under the assumption (B),
\begin{align}
\left\| \psi_+ \right\|_{L^\infty([0,T];H^{2})} \lesssim \eps^2, \qquad \left\| \psi_- - \psi \right\|_{L^\infty([0,T];H^{2})} \lesssim \eps^2,
\label{asymptotic_z_exact}
\end{align}
which immediately gives 
\begin{align}
\left\| \pe - \psi \right\|_{L^\infty([0,T];H^{2})} \le \left\| \psi_- - \psi \right\|_{L^\infty([0,T];H^{2})} + \left\| \psi_+ \right\|_{L^\infty([0,T];H^{2})}  \lesssim \eps^2.
\end{align}
\label{lemma:asymptotic_z_exact}
\end{lemma}
\begin{proof}
Noting $L_\eps^+ - L_\eps^- = \Lambda_\eps / \eps^2$ and recalling \eqref{Coeff1}, we have for $0 \le t \le T$,
\begin{align*}
\left\| \psi_+(t)\right\|_{H^{2}} = \left\| \frac{\eps^2}{i \Lambda_\eps} \big( \partial_t \pe(t) - i L_\eps^- \pe(t) \big) \right\|_{H^{2}} \le \eps^2 \big( \left\| \partial_t \pe (t) \right\|_{H^{2}} + \left\|  \pe (t) \right\|_{H^{4}} \big) \lesssim \eps^2,
\end{align*}
which implies the first estimate in \eqref{asymptotic_z_exact}.

Define $q(t) = \psi_-(t) - \psi(t)$. From \eqref{z_} and \eqref{NLS}, we have 
\begin{equation}\label{q_equation}
\begin{aligned}
& \partial_t q-i L_\eps^- q = i (L_\eps^- - \Delta)\psi + i \Lambda_\eps^{-1} (g(\pe) - g(\psi)) + i (\Lambda_\eps^{-1} - I ) g(\psi), \\
& q(0) = -\psi_+(0).
\end{aligned}
\end{equation}
Under the assumption (B) and $f \in C^4([0,+\infty))$, recalling Lemma~\ref{lemma:g} and Proposition~\ref{Proposition_stability}, we have for $ 0 \le s \le T$,
\begin{align} \label{gest_1}
\left\| g(\psi(s)) \right\|_{H^4} \lesssim \left\| \psi(s) \right\|_{H^4} \lesssim 1,
\end{align} 
and 
\begin{align} \label{gest_2}
\left\| g(\pe(s)) - g(\psi(s)) \right\|_{H^2} & \le C(M_1) \left\| \pe(s) - \psi(s) \right\|_{H^2} \notag \\
& \le C(M_1) \big( \left\| \psi_-(s)  - \psi(s) \right\|_{H^2} + \left\| \psi_+(s)\right\|_{H^2} \big) \notag \\
& \lesssim \left\| q(s) \right\|_{H^2} + \eps^2.
\end{align}
Applying Duhamel's principle to \eqref{q_equation}, we obtain
\begin{align*}
q(t) = & e^{it L_\eps^-} q(0) + i \int_0^t e^{i(t-s) L_\eps^-} \Big[ (L_\eps^- - \Delta)\psi(s) +  \Lambda_\eps^{-1} \big(g(\pe(s)) - g(\psi(s)) \big) \\
& +  (\Lambda_\eps^{-1} - I ) g(\psi(s)) \Big] ds, \qquad 0 \le t \le T.
\end{align*}
Noting \eqref{gest_1}-\eqref{gest_2} and recalling estimates in Lemma~\ref{lemma:coeffi}, we obtain $\left\| q(0) \right\|_{H^2}  = \left\| \psi_+(0)\right\|_{H^2} \lesssim \eps^2$ and 
\begin{align*}
\left\| q(t) \right\|_{H^2} \le & \left\| q(0) \right\|_{H^2} + C \eps^2 \int_0^t \big( \left\| \psi(s) \right\|_{H^6} + \left\| g(\psi(s)) \right\|_{H^4} \big) ds \\
& + C \int_0^t \left\| g(\pe(s)) - g(\psi(s)) \right\|_{H^2} ds 
\le  C \eps^2 + C \int_0^t \left\| q(s) \right\|_{H^2} ds.
\end{align*}
The proof is completed by applying Gronwall's inequality.
\end{proof}

Before we establish \eqref{thm2err}, we first show the well-posedness and uniform boundedness of implicit steps for the ill-prepared initial data.
\begin{proposition}[Uniformly first-order accuracy and well-posedness]
Under the same assumptions of Theorem~\ref{theorem:ill}, there exists a constant $\tau^* > 0$ independent of $\eps$ such that when $0 < \tau \le \tau^*$, the Picard iteration \eqref{Picard} admits a unique solution $\pe^{m+1}$ in $\{u \in H^2(\mathbb R^d): \left\| u \right\|_{H^2} \le 1 + M_1 \}$ at each time step $m \ge 1$, and we have
\begin{align}
\left\| e^n \right\|_{H^2} + \eps^2 \left\| \dot e^n \right\|_{H^1} \lesssim \tau, \qquad 0 \le n \le T/\tau. \label{uniform_1}
\end{align}
\label{proposition:wellposedness_ill}
\end{proposition}
\begin{proof}
Recalling local error functions \eqref{Local1}, we have
\begin{align*}
\xi^n(\bx) = & \int_{-\tau}^\tau
b(\tau -\theta) \Big[ g(\pe(t_n + \theta)) - g(\pe(t_n)) \Big] d\theta \\
& - \int_{-\tau}^\tau \theta b(\tau - \theta) d\theta \cdot \frac{1}{2 \tau} \int_{-\tau}^\tau \partial_\theta g(\pe(t_n + \theta)) d\theta, \qquad n \ge 1,\\
\xi^0(\bx) = & \int_{0}^\tau
b(\tau -\theta) \Big[ g(\pe( \theta)) - g(\pe(0)) \Big] d\theta.
\end{align*}
Similar to Proposition~\ref{Proposition_local}, noting \eqref{estimate_ill} and applying Taylor's expansion, we get
\begin{align*}
\left\| \xi^n \right\|_{H^2} + \eps^2 \left\| \dot \xi^n \right\|_{H^2} \lesssim \tau^2 \left\| \partial_t g(\pe) \right\|_{L^\infty([0,T];H^2)} \lesssim \tau^2, \qquad n \ge 0.
\end{align*}
Following the analogous proof of Theorem~\ref{theorem:well}, we can similarly find an $\eps$-independent constant $\tau^* >0$ such that for $0 < \tau \le \tau^*$, the well-posedness and uniform boundedness of $\pe^n$ can be established, i.e. $\left\| \pe^n \right\|_{H^2} \le 1 + M_1$, $\eps^2 \left\| \dpe^n \right\|_{H^1} \le 1 + M_1$ ($n \ge 0$). The uniformly first-order error estimate \eqref{uniform_1} then follows from the local error bound and the same stability argument. We omit details here for brevity.
\end{proof}

We have proved the convergence of Picard iteration \eqref{Picard} and uniform bounds of numerical solutions \eqref{thm2bound}. Now we shall establish the first error bound in \eqref{thm2err}.
\begin{proof}[Proof of the first estimate in \eqref{thm2err}]
The analysis is identical to the proof of Theorem~\ref{theorem:well} and the only thing needed to be modified is the local error bound, i.e. 
\begin{align*}
\left\| \xi^n \right\|_{H^2} + \eps^2 \left\| \dot \xi^n \right\|_{H^2} \lesssim \tau^3 \left\| \partial_{tt} g(\pe) \right\|_{L^\infty([0,T];H^2)} \lesssim \tau^3 \eps^{\alpha -2}, \qquad n \ge 1,
\end{align*}
where we directly apply \eqref{estimate_ill} as in Proposition~\ref{Proposition_local}.

Following the analogous proof of Theorem~\ref{theorem:well}, and recalling Proposition~\ref{proposition:wellposedness_ill}, we can easily find an $\eps$-independent $\tau_1^* >0$ such that for $ 0 < \tau \le \tau_1^*$, the first estimate in \eqref{thm2err} holds with details omitted here for brevity.
\end{proof}

We next prove the second estimate in \eqref{thm2err}. Recalling \eqref{Err_twobranches} and \eqref{error_relationship}, we obtain by triangle inequality that
\begin{align} \label{2_est_triangle}
& \left\| e^n \right\|_{H^2} + \eps^2 \left\| \dot e^n \right\|_{H^1} \lesssim  \left\| e_-^n \right\|_{H^2} + \left\| e_+^n \right\|_{H^2} \notag \\
& \lesssim \left\| \psi^n_- - \psi(t_n) \right\|_{H^2} + \left\| \psi_-(t_n) - \psi(t_n) \right\|_{H^2}  + \left\| \psi^n_+ \right\|_{H^2} + \left\| \psi_+(t_n)\right\|_{H^2}.
\end{align}
Noting Lemma~\ref{lemma:asymptotic_z_exact}, it suffices to estimate $\left\| \psi_+^n \right\|_{H^2}$ and $\left\| \psi_-^n - \psi(t_n) \right\|_{H^2}$.

\begin{proof}[Proof of the second estimate in \eqref{thm2err} and \eqref{thm2err_uniform}]
The key ingredients of analysis are (i) estimates of the numerical fast branch $\psi_+^n$, and (ii) comparison of the slow branch $\psi_-^n$ and $\psi(t_n)$.

\medskip
\noindent\textbf{Numerical fast branch.}
For $n=0,1$, we get by \eqref{asymptotic_z_exact}, \eqref{z_scheme} and Lemma~\ref{lemma:coeffi},
\begin{align*}
& \left\| \psi_+^0 \right\|_{H^2} = \left\| \psi_+(0) \right\|_{H^2} \lesssim \eps^2, \qquad \left\| \psi_+^1 \right\|_{H^2} \le \left\| \psi_+(0) \right\|_{H^2} + 2 \eps^2 \left\| g^0 \right\|_{H^2} \lesssim \eps^2.
\end{align*}
For the case $n \ge 1$, plugging $\psi_+^{n-1}$ iteratively into $\psi_+^{n+1}$ and applying Abel summation, we obtain
\begin{align*}
\psi_+^{2n} = & e^{2in \tau L_\eps^+} \psi_+^0 + A_\eps \sum_{j=1}^n e^{2i(n-j)\tau L_\eps^+} \big( I - e^{2i\tau L_\eps^+}\big) g^{2j-1} + D_+ \sum_{j=1}^n  e^{2i(n-j)\tau L_\eps^+} \delta_\tau^c g^{2j-1}\notag \\
= &  e^{2in \tau L_\eps^+} \psi_+^0 + A_\eps \Big( g^{2n-1} - e^{2in\tau L_\eps^+} g^1 +  \sum_{j=1}^{n-1} e^{2i(n-j)\tau L_\eps^+} \big( g^{2j-1} - g^{2j+1} \big) \Big) \notag \\
& + D_+ \sum_{j=1}^n  e^{2i(n-j)\tau L_\eps^+} \delta_\tau^c g^{2j-1}, \qquad n \ge1,
\end{align*}
where $A_\eps := \frac{2\eps^2}{\Lambda_\eps(I+\Lambda_\eps)}$. 
Recalling Proposition~\ref{Proposition_stability} and~\ref{proposition:wellposedness_ill}, we have
\begin{align*}
& \left\| g^{j+1} - g^{j-1} \right\|_{H^2}  \le {} C(M_1) \left\| \pe^{j+1} - \pe^{j-1} \right\|_{H^2} \\
& \lesssim {}  \left\| \pe^{j+1} - \pe(t_{j+1}) \right\|_{H^2} + \left\| \pe(t_{j+1}) - \pe(t_{j-1}) \right\|_{H^2}  + \left\| \pe(t_{j-1}) - \pe^{j-1} \right\|_{H^2} \\
& \lesssim \tau, \qquad j \ge 1.
\end{align*}
Thus from the formula of $\psi_+^{2n}$ and Lemma~\ref{lemma:g} and~\ref{lemma:coeffi}, we obtain
\begin{align}
\left\| \psi_+^{2n} \right\|_{H^2} \le &  \left\| \psi_+^{0} \right\|_{H^2} + \eps^2 \Big( \left\| g^{2n-1} \right\|_{H^2} + \left\| g^1  \right\|_{H^2} +  \sum_{j=1}^{n-1} \left\|  g^{2j-1} - g^{2j+1} \right\|_{H^2} \Big) \notag \\
& + 4 \tau \eps^2 \sum_{j=1}^n \left\| \frac{ g^{2j} - g^{2j-2} }{2\tau} \right\|_{H^2} \lesssim \eps^2 , \qquad n \ge 1 . \label{psi_+^2n}
\end{align}
Similarly, through iteration of \eqref{z_scheme}, we can apply the same Abel summation argument and get $\left\| \psi_+^{2n+1} \right\|_{H^2} \lesssim \eps^2$ ($n \ge1$) with details omitted here. Therefore, we have proved the estimate of the numerical fast branch, i.e.
\begin{align}
\left\| \psi_+^n \right\|_{H^2} \lesssim \eps^2, \qquad0 \le n \le T/\tau. \label{numerical_fast_branch}
\end{align}

\medskip
\noindent\textbf{Comparison of $\psi_-^n$ and $\psi(t_n)$.}
Recalling the limiting sEWI method \eqref{AP} and applying Duhamel's principle to \eqref{NLS}, we obtain
\begin{equation}
\begin{aligned}
& \psi(t_{n+1}) = e^{2i\tau \Delta} \psi(t_{n-1}) + C_0 g(\psi(t_n)) + D_0 \delta_\tau^c g(\psi(t_n)) + \zeta^n, \qquad n \ge 1,\\
& 
\psi(t_1) = e^{i\tau \Delta} \psi(0) + c_0 g(\psi(0)) + \zeta^0, \qquad \psi(0) = \psi_0,
\end{aligned} \label{psi_exact_scheme}
\end{equation}
where $\zeta^n$ denotes the corresponding local error. More precisely, for $n\ge1$,
\begin{align*}
& \zeta^n = i \int_{-\tau}^\tau e^{i(\tau-s) \Delta} \big[ g( \psi(t_n +s)) - g(\psi(t_n)) - s \frac{g(\psi(t_{n+1})) - g(\psi(t_{n-1}))}{2\tau} \big] ds,\\
& \zeta^0 = i \int_{0}^\tau e^{i(\tau-s) \Delta} \big[ g(\psi(s)) - g(\psi(0)) \big] ds.
\end{align*}
Under the assumption (B) and by Taylor's expansion, we have with details omitted 
\begin{align} \label{psi_local}
\left\| \zeta^0 \right\|_{H^2} \lesssim \tau^2, \qquad \left\| \zeta^n \right\|_{H^2} \lesssim \tau^3, \qquad n \ge 1.
\end{align}
Denoting $\mathcal X^n = \psi_-^n - \psi(t_n)$ ($n \ge 0 $) and subtracting \eqref{psi_exact_scheme} from \eqref{z_scheme} gives
\begin{equation}\label{Xn}
\begin{aligned}
\mathcal{X}^{n+1} =& e^{2i\tau L_\eps^-} \mathcal X^{n-1} + C_- \big( g^n - g(\psi(t_n)) \big) + D_- \delta_\tau^c\big(g^n - g(\psi(t_n))\big)  \\
& + \big(e^{2i\tau L_\eps^-} - e^{2i\tau \Delta}\big) \psi(t_{n-1}) + (C_- - C_0) g(\psi(t_n)) \\
& + (D_- - D_0) \delta_\tau^c g(\psi(t_n)) -\zeta^n , \qquad n \ge 1, \\
\mathcal X^1 = & e^{i\tau L_\eps^-}  \mathcal X^0 + \big( e^{i\tau L_\eps^-} - e^{i\tau \Delta} \big) \psi_0 + (c_- - c_0) g(\psi_0) - \zeta^0 ,\quad \mathcal X^0  = - \psi_+^0.
\end{aligned}
\end{equation}
Under the assumption (A), recalling \eqref{psi_local} and estimates in Lemma~\ref{lemma:coeffi}, we get
\begin{align*}
& \left\| \mathcal X^0 \right\|_{H^2} = \left\| \psi_+^0 \right\|_{H^2} \lesssim \eps^2, \\
& \left\| \mathcal X^1 \right\|_{H^2} \lesssim  \left\| \mathcal X^0 \right\|_{H^2} + \tau \eps^2 \big( \left\| \psi_0 \right\|_{H^6} + \left\| g( \psi_0 ) \right\|_{H^6} \big) + \left\| \zeta^0 \right\|_{H^2} \lesssim \tau^2 + \eps^2.
\end{align*}
And combining assumption (B), Proposition~\ref{Proposition_stability} and \ref{proposition:wellposedness_ill}, we have
\begin{align*}
\left\| g^n - g(\psi(t_n)) \right\|_{H^2}& \le C(M_1) \left\| \pe^n - \psi(t_n) \right\|_{H^2}\\
& \le C(M_1) \big( \left\| \psi_+^n\right\|_{H^2} + \left\| \psi_-^n - \psi(t_n) \right\|_{H^2} \big), \qquad n \ge 0,
\end{align*}
which implies by \eqref{psi_local} and Lemma~\ref{lemma:coeffi} that
\begin{align}
\left\| \mathcal{X}^{n+1}\right\|_{H^2} -\left\| \mathcal{X}^{n-1}\right\|_{H^2} \lesssim {}&  \tau \big( \left\| \mathcal{X}^{n-1}\right\|_{H^2} + \left\| \mathcal{X}^{n}\right\|_{H^2} + \left\| \mathcal{X}^{n+1}\right\|_{H^2} \notag \\
{}& + \left\| \psi_+^{n-1}\right\|_{H^2} + \left\| \psi_+^{n}\right\|_{H^2} + \left\| \psi_+^{n+1} \right\|_{H^2} \big) + \tau^3 + \tau\eps^2, \notag \\
\lesssim {}&  \tau \big( \left\| \mathcal{X}^{n-1}\right\|_{H^2} + \left\| \mathcal{X}^{n}\right\|_{H^2} + \left\| \mathcal{X}^{n+1}\right\|_{H^2} \big) + \tau^3 + \tau\eps^2. \label{X_n}
\end{align}
Then summing $n$ up in \eqref{X_n} and applying the discrete Gronwall's inequality, we can obtain the estimate
\begin{align}
\left\| \psi_-^n - \psi(t_n) \right\|_{H^2} = \left\| \mathcal X^n \right\|_{H^2} \lesssim \tau^2 + \eps^2, \qquad 0 \le n \le T/\tau. \label{slow_branch_psi}
\end{align}

Finally, we can obtain the second estimate in \eqref{thm2err} by plugging \eqref{numerical_fast_branch}, \eqref{slow_branch_psi} and Lemma~\ref{lemma:asymptotic_z_exact} into \eqref{2_est_triangle}. Since \eqref{thm2bound} has been established in Proposition~\ref{proposition:wellposedness_ill}, we can conclude the proof by choosing $\tau_2 := \min\{ \tau^*, \tau^*_1\}$.
\end{proof}

%==============================================================

\subsection{Proof of Theorem~\ref{theorem:singular} for singular initial data}
Under the same conditions of Theorem~\ref{theorem:singular}, recalling \eqref{NLSW} and Lemma~\ref{lemma:g}, we have
\begin{equation}\label{estimate_singular}
\begin{aligned}
& \left\| \partial_{tt} \pe \right\|_{L^\infty([0,T];H^{m_0})} \lesssim \eps^{\alpha-2}, \quad && \left\| g(\pe) \right\|_{L^\infty([0,T];H^{4})} \lesssim 1, \\
& \left\| \partial_{t} g(\pe) \right\|_{L^\infty([0,T];H^{4})} \lesssim \eps^{\alpha},\quad && \left\| \partial_{tt} g(\pe) \right\|_{L^\infty([0,T];H^{2})} \lesssim \eps^{\alpha-2}.
\end{aligned}
\end{equation}

\begin{lemma}\label{lemma:z_exact_singular}
Suppose $f \in C^k([0,+\infty))$ $(k \ge 4)$, under the assumption (C),
\begin{align}
\left\| \psi_+ \right\|_{L^\infty([0,T];H^2)} \lesssim \eps^{2+\alpha}, \qquad \left\| \psi_- - \psi \right\|_{L^\infty([0,T];H^2)} \lesssim \eps^{2+\alpha}. \label{singular_slowfast_exact}
\end{align}
%which immediately gives
%\begin{align*}
%\left\| \pe - \psi \right\|_{L^\infty([0,T];H^2)} \le \left\| \psi_+ \right\|_{L^\infty([0,T];H^2)} + \left\| \psi_- - \psi \right\|_{L^\infty([0,T];H^2)} \lesssim \eps^{2 + \alpha}.
%\end{align*}
\end{lemma}
\begin{proof}
The proof is identical to that of Lemma~\ref{lemma:asymptotic_z_exact} and the only thing needed to be modified is $\left\| \partial_t \pe \right\|_{H^2} = \mathcal{O}(\eps^{\alpha})$ for singular initial data.
\end{proof}

Since $\partial_t g(\pe) = \mathcal O(\eps^\alpha)$ is no longer uniformly bounded for singular initial data, to prove Theorem~\ref{theorem:singular}, we apply simultaneous mathematical induction to establish the well-posedness and two independent error estimates \eqref{thm3err} at the same time.

Recalling \eqref{Picard_operator}, we set
\begin{align*}
u^{m+1}_* = 
\begin{cases}
\pe(t_{m+1}) , \quad  \eps \ge \sqrt{\tau}, \\
\psi(t_{m+1}) , \quad  \ \eps < \sqrt{\tau},
\end{cases} \qquad \rho_m^\alpha = \left\| u_*^{m+1} - \Phi_m(u_*^{m+1}
) \right\|_{H^2},
\end{align*}
and define the closed ball
\begin{align}
p_\alpha = 1 + \frac{\alpha}{2} \in (0,1), \qquad \mathcal  B_m^\alpha = \big\{ u \in H^2(\mathbb{R}^d): \left\| u - u^{m+1}_* \right\|_{H^2} \le K \tau^{p_\alpha} \big\}, \label{ball_singular}
\end{align}
where $K$ is a constant independent of $\eps$ and $\tau$ to be specified later.

Before convergence analysis, we first present the estimates of local errors. Since the proof is analogous to that of Proposition~\ref{Proposition_local}, we omit details here.
\begin{proposition}[Local errors for singular initial data] Under the assumptions of Theorem~\ref{theorem:singular}, we have
\begin{align}
\left\| \xi^0 \right\|_{H^{2}} + \eps^2 \left\| \dot \xi^0 \right\|_{H^{2}} \lesssim \tau^2 \eps^\alpha,  \quad \left\| \xi^n \right\|_{H^{2}} + \eps^2 \left\| \dot \xi^n \right\|_{H^{2}} \lesssim \tau^3 \eps^{\alpha-2}, \quad n \ge 1 . \label{localerror_singular} \end{align}
Then by noting \eqref{local_error_relation}, we get
\begin{align}
\left\| \xi^0_\pm \right\|_{H^{2}}  \lesssim \tau^2 \eps^\alpha,  \qquad \left\| \xi^n_\pm \right\|_{H^{2}} \lesssim \tau^3 \eps^{\alpha-2}, \qquad n \ge 1. \label{local_branches_est_singular}
\end{align} \label{Proposition_local_singular}
\end{proposition}

Then we establish the error analysis for singular initial data.
\begin{proof}[Proof of Theorem~\ref{theorem:singular}] 
For the first step, on one hand, we recall \eqref{first_step_z_error} and Proposition~\ref{Proposition_local_singular}, and obtain
\begin{align*}
\mathcal E^0=0, \qquad \mathcal E^1 = \left\| \xi^0_- \right\|_{H^2} + \left\| \xi^0_+ \right\|_{H^2} \lesssim \tau^2 \eps^\alpha \lesssim \tau^2 \eps^{\alpha-2}.
\end{align*}
On the other hand, recalling Lemma~\ref{lemma:g}, \ref{lemma:coeffi} and~\ref{lemma:z_exact_singular}, we have from \eqref{z_scheme},
\begin{align}
& \left\| \psi_+^1 \right\|_{H^2} \le \left\| \psi_+(0) \right\|_{H^2} + 2 \eps^2 \left\| g(\psi_0)\right\|_{H^2} \lesssim \eps^{2+\alpha},\notag \\
& \left\| e_+^1 \right\|_{H^2} \le \left\| \psi_+^1 \right\|_{H^2} + \left\| \psi_+(t_1) \right\|_{H^2} \lesssim \eps^{2 +\alpha}. \label{ep_1_singular}
\end{align}
And noting \eqref{Xn}, \eqref{psi_local}, Lemma~\ref{lemma:coeffi} and~\ref{lemma:z_exact_singular}, we get $\left\| \mathcal X^0 \right\|_{H^2} =  \left\| \psi_+^0 \right\|_{H^2} \lesssim \eps^{2+\alpha}$,
\begin{align*}
\left\| \mathcal X^1 \right\|_{H^2} \lesssim & \left\| \mathcal X^0 \right\|_{H^2} + \tau \eps^2 \big( \left\| \psi_0 \right\|_{H^6} + \left\| g(\psi_0) \right\|_{H^6} \big) + \left\| \zeta^0 \right\|_{H^2} \lesssim \tau^2 + \eps^{2 +\alpha}, \\
\left\| e_-^1 \right\|_{H^2} \le & \left\| \mathcal X^1 \right\|_{H^2} + \left\| \psi_-(t_1) - \psi(t_1) \right\|_{H^2} 
\lesssim  \tau^2 + \eps^{2 + \alpha},
\end{align*}
which implies by \eqref{ep_1_singular} that
\begin{align*}
 \mathcal E^1  = \left\| e_+^1 \right\|_{H^2}  + \left\| e_-^1 \right\|_{H^2}  \lesssim \tau^2 +  \eps^{2 + \alpha}.
\end{align*}
Thus by noting \eqref{error_relationship}, \eqref{thm3err} holds for $n = 0,1$, and this immediately gives \eqref{thm3err_uniform}. By triangle inequality, we know for sufficiently small $\tau$, \eqref{thm3bound} also holds for $n = 0,1$.

\medskip
\noindent\textbf{Simultaneous induction assumption:}
Let $m \ge1$ and assume there exists an $\eps$-independent $\hat \tau>0$, such that when $0 < \tau \le \hat \tau$, \eqref{thm3err}-\eqref{thm3err_uniform} are valid for $n = 0,1,\ldots,m$ with $\left\| e^n \right\|_{H^{2}} + \eps^2 \left\| \dot e^n \right\|_{H^{1 }}$ replaced by $\mathcal{E}^n$, and
\begin{align}
\left\| \psi_+^n \right\|_{H^2} \lesssim \eps^{2+\alpha}, \qquad \left\| \mathcal X^n \right\|_{H^2} \lesssim \tau^2 + \eps^{2+\alpha}, \qquad n = 0,1,\ldots,m. \label{induction_singular}
\end{align}

Then we are going to prove the case $n = m+1$. Following the construction in Proposition~\ref{Proposition_newv}, we first establish the well-posedness of $\pe^{m+1}$.

\medskip
\noindent\textbf{Case I: $\eps \ge \sqrt{\tau}$.}
In this regime, $u_*^{m+1} = \pe(t_{m+1})$ and analysis is identical to \eqref{est_rho_m} and \eqref{intial_guess_estimate}. Noting \eqref{estimate_singular} and Proposition~\ref{Proposition_local_singular}, we have with details omitted here
\begin{align*}
& \rho_m^\alpha \le \mathcal E^{m-1} + C(M_1)\tau ( \mathcal E^{m-1} + \mathcal E^m) +  \left\| \xi^m \right\|_{H^2} \lesssim \tau^{p_\alpha} + \tau^3 \eps^{\alpha-2} \lesssim \tau^{p_\alpha},\\
&\left\| \pe^m - \pe(t_{m+1}) \right\|_{H^2} \le \mathcal E^m + \tau \left\| \partial_t \pe \right\|_{L^\infty([0,T];H^2)} \lesssim \tau^{p_\alpha} + \tau \eps^\alpha \lesssim \tau^{p_\alpha} ,
\end{align*}
where we have used the induction assumption and $\eps \ge \sqrt{\tau}$.

\medskip
\noindent\textbf{Case II: $\eps < \sqrt{\tau}$.}
In this regime, $u_*^{m+1} = \psi(t_{m+1})$. Subtracting the NLS flow \eqref{psi_exact_scheme} from \eqref{Picard_operator} and recalling \eqref{v_z_scheme}-\eqref{z_scheme}, we have
\begin{align*}
&\psi(t_{m+1})-\Phi_m (\psi(t_{m+1}) )\\
&\ =\left(e^{2i\tau\Delta}-e^{2i\tau L_\varepsilon^-}\right)
\psi(t_{m-1})
-e^{2i\tau L_\varepsilon^-} \mathcal X^{m-1}
-e^{2i\tau L_\varepsilon^+} \psi_+^{m-1} 
+\left(C_0-C_-\right) g(\psi(t_m))\\
&\ \ \ -C_-\big(g^m-g(\psi(t_m)) \big)
-C_+ g^m 
+\left(D_0-D_-\right) \delta_\tau^c g(\psi(t_m))\\
&\ \ \ -\frac{D_-}{2\tau} \left(g(\psi(t_{m-1})) - g^{m-1} \right) 
- \frac{D_+}{2\tau}\left( g(\psi(t_{m+1}))-g^{m-1}\right)
+\zeta^m ,
\end{align*}
where $\mathcal X^n= \psi_-^n - \psi(t_n)$. Noting \eqref{psi_local}, Proposition~\ref{Proposition_stability} and Lemma~\ref{lemma:coeffi}, we have
\begin{align*}
\rho_m^\alpha &\lesssim  \left\| \mathcal X^{m-1} \right\|_{H^2} + \left\| \psi_+^{m-1} \right\|_{H^2} + \tau \eps^2 \big( \left\| \psi \right\|_{L^\infty([0,T];H^6)} + \left\| g(\psi) \right\|_{L^\infty([0,T];H^6)} \big) \\
&\ \ + \tau \big( \left\| \mathcal X^m \right\|_{H^2} + \left\| \mathcal X^{m-1} \right\|_{H^2} + \left\| \psi_+^m \right\|_{H^2} + \left\| \psi_+^{m-1} \right\|_{H^2} \big)  + \eps^2 \big( \left\| g(\pe^m)\right\|_{H^2}  \\
&\ \ + \left\| g(\psi) \right\|_{L^\infty([0,T];H^2)} +  \left\| g(\pe^{m-1}) \right\|_{H^2} \big) + \tau^3\\
& \lesssim \tau^2 + \eps^{2 + \alpha} \lesssim \tau^{p_\alpha}.
\end{align*}
Furthermore, 
\begin{align*}
\left\| \pe^m - \psi(t_{m+1}) \right\|_{H^2} & \le \left\| \mathcal X^m \right\|_{H^2} + \left\| \psi_+^m \right\|_{H^2} + \left\| \psi(t_m) - \psi(t_{m+1}) \right\|_{H^2} \\
& \lesssim \tau^2 + \eps^{2 + \alpha} + \tau \lesssim \tau^{p_\alpha}.
\end{align*}

\medskip
\noindent\textbf{Well-posedness.} 
The preceding analysis shows that
\begin{align}
\rho_m^\alpha = \left\| u_*^{m+1} - \Phi_m(u_*^{m+1}) \right\|_{H^2} \le C_1 \tau^{p_\alpha}, \qquad \left\| \pe^m - u_*^{m+1} \right\|_{H^2} \le C_2 \tau^{p_\alpha}.
\end{align}
Therefore, we choose $K \ge 2 \max \{ C_1, C(M_1)C_2\}$ in \eqref{ball_singular} and let $0 < \hat \tau_1 < \min\{ K^{-1/p_\alpha}, \frac{1}{ 2 C(M_1)} , \hat \tau \}$. When $0 < \tau \le \hat \tau_1$, we can follow the analogous proof of \eqref{Phim_ball}-\eqref{first_iteration_ball}, and show that (i) $\mathcal B_m^\alpha \subseteq \{ u\in H^2(\mathbb R^d): \left\| u \right\|_{H^2} \le 1 + M_1 \}$, (ii) $\Phi_m$ maps $\mathcal B_m^\alpha$ into itself and is a contraction \eqref{Est_Phi_m} there, and (iii) the first iteration $\pe^{m+1,(1)}$ enters $\mathcal B_m^\alpha$. The Banach fixed-point theorem gives the well-posedness of $\pe^{m+1} \in \mathcal B_m^\alpha$ and the uniform bound \eqref{thm3bound} follows from $\mathcal B_m^\alpha \subseteq \{ u \in H^2(\mathbb R^d) : \left\| u \right\|_{H^2} \le 1 + M_1 \}$. We omit details here for brevity.

\medskip
\noindent\textbf{Error estimates.}
Once the well-posedness and uniform bound of $\pe^{m+1}$ has been established, recalling the error equation \eqref{error_equation_z}, Proposition~\ref{Proposition_stability} and~\ref{Proposition_local_singular}, we can follow the analysis of \eqref{global_est2} and get
\begin{align*}
\mathcal E^{n+1} - \mathcal E^{n-1} \lesssim \tau ( \mathcal E^{n-1} + \mathcal E^n +  \mathcal E^{n+1} ) + \tau^3 \eps^{\alpha-2}, \qquad 1 \le n \le m.
\end{align*}
Since $\mathcal E^0 = 0$, $\mathcal E^1 \lesssim \tau^2 \eps^{\alpha-2}$, for sufficiently small $\tau$, we absorb $\tau \mathcal E^{n+1}$, sum up $n$ over odd and even indices, apply discrete Gronwall's inequality and get
\begin{align}
\mathcal E^{m+1} \lesssim \tau^2 \eps^{\alpha-2}. \label{e_m+1_singular}
\end{align}

We next prove the second estimate. Iterating the fast branch scheme \eqref{z_scheme} and applying the Abel summation used in \eqref{psi_+^2n}, we similarly have
\begin{align}
\left\| \psi_+^{n+1} \right\|_{H^2} \lesssim \eps^{2+\alpha} + \eps^2 \sum_{j = 1}^n \left\| g^{j+1} - g^{j-1} \right\|_{H^2}, \qquad 1 \le n \le m. \label{psi+_singular_m+1}
\end{align}
If $\eps \ge \sqrt{\tau}$, Proposition~\ref{Proposition_stability}, uniform bounds \eqref{thm3bound}, assumption (C), and \eqref{e_m+1_singular} imply
\begin{align*}
\left\| g^{j+1} - g^{j-1} \right\|_{H^2}  & \le C(M_1) \left\| \pe^{j+1} - \pe^{j-1} \right\|_{H^2} 
\lesssim   \mathcal E^{j+1} + \mathcal E^{j-1} + \tau \left\|\partial_t \pe \right\|_{L^\infty([0,T];H^2)} \\
& \lesssim \tau^2 \eps^{\alpha -2} +  \tau \eps^\alpha \lesssim \tau \eps^{\alpha},
\end{align*}
which immediately gives $\left\| \psi_+^{m+1} \right\|_{H^2} \lesssim \eps^{2 + \alpha}$ by \eqref{psi+_singular_m+1} with $n = m$. Substituting this estimate into the first inequality in \eqref{X_n} and applying discrete Gronwall's inequality, we obtain $\left\| \mathcal{X}^{m+1} \right\|_{H^2} \lesssim\tau^2 + \eps^{2+\alpha}$.\\
If $\eps < \sqrt{\tau}$, noting Proposition~\ref{Proposition_stability}, $\pe^n = \psi_-^n + \psi_+^n$ and $\mathcal X^n = \psi_-^n -\psi(t_n)$, we have
\begin{align}
& \left\| g^{j+1} - g^{j-1} \right\|_{H^2}  \le {}  C(M_1) \left\| \pe^{j+1} - \pe^{j-1} \right\|_{H^2} \notag \\
& \lesssim {}  \left\| \psi_+^{j+1} \right\|_{H^2} + \left\| \psi_+^{j-1} \right\|_{H^2} + \left\| \mathcal X^{j+1} \right\|_{H^2} + \left\| \mathcal X^{j-1} \right\|_{H^2}  + \tau \sup_{0\le t \le T} \left\|\partial_t \psi \right\|_{H^2}. \label{g_2step_singular}
\end{align}
Inserting \eqref{g_2step_singular} into \eqref{psi+_singular_m+1}, summing $n$ up for the first inequality in \eqref{X_n} over odd and even indices, and adding the two estimates together, we get by $\eps^2 <\tau$,
\begin{align*}
\left\| \psi_+^{n+1}\right\|_{H^2} + \left\| \mathcal X^{n+1}\right\|_{H^2} \lesssim \tau^2 + \eps^{2 + \alpha} + \tau \sum_{j=0}^{n+1} \big( \left\| \psi_+^{j}\right\|_{H^2} + \left\| \mathcal X^{j}\right\|_{H^2} \big), \ 1 \le n \le m.
\end{align*}
Choosing $\tau$ sufficiently small and applying discrete Gronwall's inequality, we have
\begin{align}
\left\| \psi_+^{m+1}\right\|_{H^2} + \left\| \mathcal X^{m+1}\right\|_{H^2} \lesssim \tau^2 + \eps^{2 + \alpha}. \label{psi+X(m+1)}
\end{align}
Finally, substituting \eqref{g_2step_singular} and \eqref{psi+X(m+1)} into \eqref{psi+_singular_m+1}, and noting $\eps^2 < \tau$, we can easily find that $\left\| \psi_+^{m+1} \right\|_{H^2} \lesssim \eps^{2 + \alpha}$ also holds when $\eps < \sqrt{\tau}$.

Therefore, for any $0 < \eps \le 1$, we apply Lemma~\ref{lemma:z_exact_singular} and obtain
\begin{align*}
\mathcal E^{m+1} & \le \left\| \psi_+^{m+1} \right\|_{H^2} + \left\| \psi_+(t_{m+1}) \right\|_{H^2} + \left\| \mathcal X^{m+1} \right\|_{H^2} +  \left\| \psi_-(t_{m+1}) - \psi(t_{m+1}) \right\|_{H^2} \\
& \lesssim \tau^2 + \eps^{2 + \alpha},
\end{align*}
which, together with \eqref{e_m+1_singular}, shows \eqref{thm3err}-\eqref{thm3bound} and \eqref{induction_singular} are valid for $n = m+1$. The simultaneous induction is closed by choosing $0 <\tau_3< \hat \tau_1$ sufficiently small.
\end{proof}

\section{Convergence of the sAP-EWI to the limiting sEWI} \label{sec:AP}

In this section, we rigorously establish the asymptotic convergence of sAP-EWI \eqref{isAP-EWI} for NLSW towards the sEWI \eqref{AP} for NLS when $\eps\to0^+$.

\begin{theorem}
Under the assumption (A), let $\alpha>-2$ and assume one of the following conditions is satisfied:
\begin{enumerate}
\item Assumption (B) and $f  \in C^5([0,+\infty))$ hold when $\alpha \ge 2$;
\item Assumption (B) and $f  \in C^6([0,+\infty))$ hold when $0 \le \alpha <2 $;
\item Assumption (C) and $f  \in C^6([0,+\infty))$ hold when $-2 < \alpha <0$.
\end{enumerate}
Then there exists a constant $\tau_4>0$ independent of $\eps$ such that when $0 < \tau \le \tau_4$, 
\begin{align}
\left\| \pe^n - \psi^n \right\|_{L^2} \lesssim  \eps^{2 + \min\{\alpha,0\} } ,\qquad 0 < \eps \le 1,\qquad 0 \le n \le T/\tau,
\end{align}
where $\pe^n$ and $\psi^n$ are defined in \eqref{isAP-EWI} and \eqref{AP}, respectively.
\label{theorem:AP}
\end{theorem}
%==============================================================

For the subsequent asymptotic analysis, we require a $H^4$-bound of $\psi^n$ in \eqref{AP}. Recalling the exact flow \eqref{psi_exact_scheme} and the assumption $f \in C^k([0,+\infty))$ ($k\ge5$) in Theorem~\ref{theorem:AP}, we have
\begin{align*}
& \left\| \zeta^n \right\|_{H^4} \lesssim \tau^2 \left\| \partial_t g(\psi) \right\|_{L^\infty([0,T];H^4)} \lesssim \tau^2, \qquad  n \ge 0,
\end{align*}
where we apply Taylor's expansion. And this implies estimates
\begin{align}
\left\| \psi(t_n) - \psi^n \right\|_{H^4} \lesssim \tau, \qquad \left\| \psi^n \right\|_{H^4} \le 1 + M_1, \qquad n \ge 0. \label{psi_err_bound}
\end{align}
The analysis is similar to Theorem~\ref{theorem:well} and details are omitted here for brevity. Then we shall establish the asymptotic estimates.
\begin{proof}[Proof of Theorem~\ref{theorem:AP}]
Noting $\pe^n= \psi_-^n + \psi_+^n$, it suffices to estimate $\left\| \psi_+^n \right\|_{L^2}$ and $\left\| \psi_-^n - \psi^n \right\|_{L^2}$. First we can follow the proof of the numerical fast branch \eqref{numerical_fast_branch} and \eqref{induction_singular}, and obtain similar results for any $ \alpha > -2$ in \eqref{initial_data}, i.e. $\left\| \psi_+^n\right\|_{L^2} \lesssim \eps^{2 + \min\{ \alpha,0\}}$ ($n \ge 0$). We omit details here for brevity.

Then denoting $\mathcal Y^n = \psi_-^n - \psi^n$ $( n \ge 0)$, we subtract \eqref{AP} from \eqref{z_scheme} and get
\begin{align*}
 \mathcal Y^0 = {} & - \psi_+^0, \qquad \mathcal Y^1 = e^{i\tau L_\eps^-} \mathcal Y^0 + \big( e^{i\tau L_\eps^-} - e^{i\tau\Delta} \big) \psi^0 + (c_- -c_0) g(\psi^0),\\
\mathcal{Y}^{n+1} ={} & e^{2i\tau L_\eps^-} \mathcal Y^{n-1} + C_- \big( g(\pe^n) - g(\psi^n) \big) + D_- \delta_\tau^c\big(g(\pe^n) - g(\psi^n) \big) \notag \\
& + \big(e^{2i\tau L_\eps^-} - e^{2i\tau \Delta}\big) \psi^{n-1} + (C_- - C_0) g(\psi^n) + (D_- - D_0) \delta_\tau^c g(\psi^n).
\end{align*}
Noting \eqref{thm1bound}, \eqref{thm2bound}, \eqref{thm3bound} and \eqref{psi_err_bound}, we have by bilinear estimate \eqref{bilinear_estimate} that
\begin{align*}
& \left\| \pe^n \right\|_{L^\infty} +\left\| \psi^n \right\|_{L^\infty} \le C \big( \left\| \pe^n \right\|_{H^2} +\left\| \psi^n \right\|_{H^2} \big) \le 2 C (1 +M_1) := C_0 , \quad n \ge0.
\end{align*}
Denoting $ L_f= \sup_{0 \le s \le  C_0^2} \{ |f(s)|, |f'(s)|\}$, we get
\begin{align*}
& \left\| g(\pe^n) - g(\psi^n) \right\|_{L^2} \le \left\| f(|\pe^n|^2) (\pe^n - \psi^n) \right\|_{L^2} + \left\| \big( f(|\pe^n|^2) - f(|\psi^n |^2) \big) \psi^n \right\|_{L^2} \\
& \le L_f \left\| \pe^n - \psi^n \right\|_{L^2} + L_f \left\| \psi^n \right\|_{L^\infty} \left\| |\pe^n|^2 - |\psi^n|^2 \right\|_{L^2} \\
& \le L_f \left\| \pe^n - \psi^n \right\|_{L^2} + L_f \left\| \psi^n \right\|_{L^\infty} \big( \left\| \pe^n \right\|_{L^\infty} + \left\| \psi^n \right\|_{L^\infty} \big) \left\| \pe^n- \psi^n \right\|_{L^2} \\
& \lesssim \left\| \pe^n - \psi^n \right\|_{L^2} \lesssim \left\| \psi_-^n - \psi^n \right\|_{L^2} + \left\| \psi_+^n \right\|_{L^2}.
\end{align*}
Thus recalling \eqref{asymptotic_z_exact}, \eqref{singular_slowfast_exact} and Lemma~\ref{lemma:coeffi}, we obtain $\left\| \mathcal{Y}^0 \right\|_{L^2} \lesssim \eps^{2 + \min\{ \alpha,0\}}$ and
\begin{align*}
\left\| \mathcal Y^1 \right\|_{L^2} \lesssim {} & \left\| \mathcal Y^0 \right\|_{L^2} + \tau \eps^2 \big(  \left\| \psi^0 \right\|_{H^4} + \left\| g(\psi^0) \right\|_{H^4} \big) \lesssim \eps^{2 + \min\{ \alpha,0\}}, \\
\left\| \mathcal Y^{n+1} \right\|_{L^2} \le{} &  \left\| \mathcal Y^{n-1} \right\|_{L^2}  + C \tau \big( \left\| \mathcal Y^{n-1} \right\|_{L^2} + \left\| \psi_+^{n-1} \right\|_{L^2}+ \left\| \mathcal Y^{n} \right\|_{L^2} + \left\| \psi_+^n \right\|_{L^2}  \\
& + \left\| \mathcal Y^{n+1} \right\|_{L^2} + \left\| \psi_+^{n+1} \right\|_{L^2} \big) + C \tau \eps^2 \big(  \left\| \psi^{n-1} \right\|_{H^4} + \left\| g(\psi^{n-1}) \right\|_{H^4} \\
& + \left\| g(\psi^n) \right\|_{H^4} + \left\| g(\psi^{n+1}) \right\|_{H^4} \big).
\end{align*}
Noticing $\left\| \psi_+^n\right\|_{L^2} \lesssim \eps^{2 + \min\{ \alpha,0\}}$ and \eqref{psi_err_bound}, we can find an $\eps$-independent $\hat \tau_2 >0$ such that when $0 < \tau \le \hat \tau_2$,
\begin{align*}
\left\| \mathcal Y^{n+1} \right\|_{L^2} -  \left\| \mathcal Y^{n-1} \right\|_{L^2}  \lesssim \tau \big( \left\| \mathcal Y^{n-1} \right\|_{L^2} + \left\| \mathcal Y^{n} \right\|_{L^2}  \big)   + \tau \eps^{2 + \min\{ \alpha,0\}}.
\end{align*}
Then the discrete Gronwall's inequality gives
\begin{align*}
\left\| \psi_-^n - \psi^n \right\|_{L^2} = \left\| \mathcal Y^n \right\|_{L^2} \lesssim \eps^{2 + \min\{ \alpha,0\}}, \qquad 0 \le n \le T/\tau,
\end{align*}
which implies
\begin{align*}
    \left\| \pe^n - \psi^n \right\|_{L^2} \le \left\| \psi_-^n - \psi^n \right\|_{L^2} + \left\| \psi_+^n \right\|_{L^2} \lesssim \eps^{2 + \min\{ \alpha,0\}}, \qquad 0 \le n \le T/\tau.
\end{align*}
The proof is completed by choosing $\tau_4 = \min\{\tau_1, \tau_2, \tau_3, \hat \tau_2 \}$.
\end{proof}

\section{Numerical results}\label{sec:numerics}
In this section, we shall present some numerical examples to validate our error estimates and to demonstrate the good long-time performance of the newly proposed sAP-EWI \eqref{isAP-EWI}. In addition, the scheme is also applied to numerically study the convergence of the NLSW \eqref{NLSW} to the NLS \eqref{NLS} when $\eps\to0^+$. For simplicity, we only consider the one dimensional case ($d=1$) in the following and take the nonlinearity as $f(|z|^2) = -|z|^2$.

\subsection{Accuracy test}
We choose the following initial data in \eqref{NLSW} and \eqref{initial_data}
\begin{align}\label{nume_ini}
\psi_0(x) = \frac{1}{2} \mathrm{sech}(x^2), \qquad w(x) = e^{-x^2/2}, \qquad x \in \mathbb R.
\end{align}

To quantify the errors, we introduce error functions as 
\begin{align*}
e^\eps_{\tau}(t_n):= \left\| \pe(\cdot,t_n) - \pe^n \right\|_{H^2}, \qquad e_\tau^*(t_n):=\max_{0 < \eps \le 1} \{ e^\eps_\tau(t_n) \}, \qquad n \ge 0,
\end{align*}
and test the following three cases of initial data:
\begin{equation}\label{nume_3_cases}
\begin{aligned}
& \textit{Case I.} && \  \text{$\alpha=2$, i.e. well-prepared initial data,}\\
& \textit{Case II.} && \  \text{$\alpha=0$, i.e. ill-prepared initial data,}\\
& \textit{Case III.}  && \  \text{$\alpha=-1$, i.e. singular initial data with bounded energy.}
\end{aligned}
\end{equation}

% ISAP_EWI =============== alpha = 2 ====================
\begin{table}[ht!]
\centering
\caption{Temporal errors of sAP-EWI at $t=1$ for Case I ($\alpha=2$).}
\label{tab:a=2}
\begin{tabular}{@{}llllllll@{}}
\hline
{$e^\varepsilon_{\tau}(1)$}
& {$\tau_0=0.1$}
& {$\tau_0/2^2$}
& {$\tau_0/2^4$}
& {$\tau_0/2^6$}
& {$\tau_0/2^8$}
& {$\tau_0/2^{10}$}
& {$\tau_0/2^{12}$}
\\
\hline

{$\varepsilon_0=\frac12$}
& 9.73E-3 & 9.50E-4
& 6.22E-5 & 3.90E-6
& 2.44E-7 & 1.52E-8
& 9.54E-10
\\
rate
& {---} & 1.68 & 1.97
& 2.00 & 2.00 & 2.00
& 2.00
\\
\hline

{$\varepsilon_0/2^2$}
& 1.22E-2 & 1.64E-3
& 1.49E-4 & 9.97E-6
& 6.26E-7 & 3.91E-8
& 2.44E-9
\\
rate
& {---} & 1.44 & 1.73
& 1.95 & 2.00 & 2.00
& 2.00
\\
\hline

{$\varepsilon_0/2^4$}
& 2.09E-2 & 2.01E-3
& 1.74E-4 & 1.10E-5
& 9.49E-7 & 6.15E-8
& 3.84E-9
\\
rate
& {---} & 1.69 & 1.76
& 1.99 & 1.77 & 1.97
& 2.00
\\
\hline

{$\varepsilon_0/2^6$}
& 2.25E-2 & 2.07E-3
& 1.81E-4 & 1.17E-5
& 7.29E-7 & 4.63E-8
& 4.04E-9
\\
rate
& {---} & 1.72 & 1.76
& 1.97 & 2.00 & 1.99
& 1.76
\\
\hline

{$\varepsilon_0/2^8$}
& 2.26E-2 & 2.07E-3
& 1.81E-4 & 1.18E-5
& 7.36E-7 & 4.60E-8
& 2.86E-9
\\
rate
& {---} & 1.72 & 1.76
& 1.97 & 2.00 & 2.00
& 2.00
\\
\hline

{$\varepsilon_0/2^{10}$}
& 2.26E-2 & 2.07E-3
& 1.81E-4 & 1.18E-5
& 7.37E-7 & 4.60E-8
& 2.87E-9
\\
rate
& {---} & 1.72 & 1.76
& 1.97 & 2.00 & 2.00
& 2.00
\\
\hline

{$\varepsilon_0/2^{12}$}
& 2.26E-2 & 2.07E-3
& 1.81E-4 & 1.18E-5
& 7.37E-7 & 4.60E-8
& 2.86E-9
\\
rate
& {---} & 1.72 & 1.76
& 1.97 & 2.00 & 2.00
& 2.00
\\
%\hline\hline
%{$e^*_{\tau}(1)$} & 2.26E-02 & 2.07E-03 & 1.81E-04 & 1.18E-05 & 9.49E-07 & 6.15E-08 & 4.04E-09 \\
%rate & {---} & 1.72 & 1.76 & 1.97 & 1.82 & 1.97 & 1.96
%\\
\hline
\end{tabular}
\end{table}

% ISAP_EWI =============== alpha = 0 ====================
\begin{table}
\centering
\caption{Temporal errors of sAP-EWI at $t=1$ for Case II ($\alpha=0$).}
\label{tab:a=0}
\begin{tabular}{@{}llllllll@{}}
\hline
{$e^\varepsilon_{\tau}(1)$}
& {$\tau_0=0.1$}
& {$\tau_0/2^2$}
& {$\tau_0/2^4$}
& {$\tau_0/2^6$}
& {$\tau_0/2^8$}
& {$\tau_0/2^{10}$}
& {$\tau_0/2^{12}$}
\\
\hline

{$\varepsilon_0=\frac12$}
& 1.37E-2 & 1.31E-3
& 8.49E-5 & 5.32E-6
& 3.32E-7 & 2.08E-8
& 1.29E-9
\\
rate
& {---} & 1.70 & 1.97
& 2.00 & 2.00 & 2.00
& 2.00
\\
\hline

{$\varepsilon_0/2$}
& 1.45E-2 & 2.02E-3
& 1.45E-4 & 9.13E-6
& 5.71E-7 & 3.57E-8
& 2.23E-9
\\
rate
& {---} & 1.42 & 1.90
& 1.99 & 2.00 & 2.00
& 2.00
\\
\hline

{$\varepsilon_0/2^2$}
& 2.11E-2 & 1.77E-3
& 3.51E-4 & 2.38E-5
& 1.49E-6 & 9.33E-8
& 5.81E-9
\\
rate
& {---} & 1.79 & 1.17
& 1.94 & 2.00 & 2.00
& 2.00
\\
\hline

{$\varepsilon_0/2^3$}
& 1.82E-2 & 4.71E-3
& 1.93E-4 & 7.88E-5
& 5.31E-6 & 3.33E-7
& 2.08E-8
\\
rate
& {---} & 0.97 & 2.31
& 0.64 & 1.95 & 2.00
& 2.00
\\
\hline

{$\varepsilon_0/2^4$}
& 2.11E-2 & 2.19E-3
& 8.02E-4 & 2.89E-5
& 1.94E-5 & 1.30E-6
& 8.14E-8
\\
rate
& {---} & 1.63 & 0.72
& 2.40 & 0.29 & 1.95
& 2.00
\\
\hline

{$\varepsilon_0/2^5$}
& 2.22E-2 & 2.08E-3
& 2.61E-4 & 1.90E-4
& 6.60E-6 & 4.83E-6
& 3.23E-7
\\
rate
& {---} & 1.71 & 1.50
& 0.23 & 2.42 & 0.23
& 1.95
\\
\hline

{$\varepsilon_0/2^6$}
& 2.25E-2 & 2.07E-3
& 1.87E-4 & 4.87E-5
& 4.74E-5 & 1.63E-6
& 1.20E-6
\\
rate
& {---} & 1.72 & 1.74
& 0.97 & 0.02 & 2.43
& 0.22
\\
\hline

{$\varepsilon_0/2^7$}
& 2.26E-2 & 2.07E-3
& 1.82E-4 & 1.66E-5
& 1.19E-5 & 1.19E-5
& 3.86E-7
\\
rate
& {---} & 1.72 & 1.76
& 1.73 & 0.24 & 0.00
& 2.47
\\
\hline

{$\varepsilon_0/2^{8}$}
& 2.26E-2 & 2.07E-3
& 1.81E-4 & 1.21E-5
& 3.11E-6 & 3.05E-6
& 3.05E-6
\\
rate
& {---} & 1.72 & 1.76
& 1.95 & 0.98 & 0.01
& 0.00
\\
\hline

{$\varepsilon_0/2^{15}$}
& 2.26E-2 & 2.07E-3
& 1.81E-4 & 1.18E-5
& 7.37E-7 & 4.60E-8
& 2.87E-9
\\
rate
& {---} & 1.72 & 1.76
& 1.97 & 2.00 & 2.00
& 2.00
\\
\hline\hline

{$e^*_{\tau}(1)$}
& 2.26E-2 & 4.71E-3
& 8.02E-4 & 1.90E-4
& 4.74E-5 & 1.19E-5
& 3.05E-6
\\
rate
& {---} & 1.13 & 1.28
& 1.04 & 1.00 & 1.00
& 0.98
\\
\hline
\end{tabular}
\end{table}

% ISAP_EWI =============== alpha = -1 ====================
\begin{table}
\centering
\caption{Temporal errors of sAP-EWI at $t=1$ for Case III ($\alpha=-1$).}
\label{tab:a=-1}
\begin{tabular}{@{}llllllll@{}}
\hline
{$e^\varepsilon_{\tau}(1)$}
& {$\tau_0=0.1$}
& {$\tau_0/2^2$}
& {$\tau_0/2^4$}
& {$\tau_0/2^6$}
& {$\tau_0/2^8$}
& {$\tau_0/2^{10}$}
& {$\tau_0/2^{12}$}
\\
\hline

{$\varepsilon_0=\frac12$}
& 3.07E-2 & 2.56E-3
& 1.64E-4 & 1.03E-5
& 6.44E-7 & 4.03E-8
& 2.50E-9
\\
rate
& {---} & 1.79 & 1.98
& 2.00 & 2.00 & 2.00
& 2.00
\\
\hline

{$\varepsilon_0/2$}
& 5.34E-2 & 7.60E-3
& 5.34E-4 & 3.37E-5
& 2.11E-6 & 1.32E-7
& 8.20E-9
\\
rate
& {---} & 1.41 & 1.92
& 1.99 & 2.00 & 2.00
& 2.00
\\
\hline

{$\varepsilon_0/2^2$}
& 1.21E-1 & 6.98E-3
& 2.73E-3 & 1.85E-4
& 1.16E-5 & 7.27E-7
& 4.53E-8
\\
rate
& {---} & 2.06 & 0.68
& 1.94 & 2.00 & 2.00
& 2.00
\\
\hline

{$\varepsilon_0/2^3$}
& 6.75E-2 & 6.20E-2
& 1.93E-3 & 1.27E-3
& 8.53E-5 & 5.35E-6
& 3.33E-7
\\
rate
& {---} & 0.06 & 2.50
& 0.30 & 1.95 & 2.00
& 2.00
\\
\hline

{$\varepsilon_0/2^4$}
& 3.65E-2 & 2.50E-2
& 2.48E-2 & 8.61E-4
& 6.20E-4 & 4.17E-5
& 2.61E-6
\\
rate
& {---} & 0.27 & 0.01
& 2.42 & 0.24 & 1.95
& 2.00
\\
\hline

{$\varepsilon_0/2^5$}
& 2.64E-2 & 1.24E-2
& 1.21E-2 & 1.21E-2
& 4.21E-4 & 3.09E-4
& 2.07E-5
\\
rate
& {---} & 0.55 & 0.01
& 0.00 & 2.42 & 0.22
& 1.95
\\
\hline

{$\varepsilon_0/2^6$}
& 2.32E-2 & 6.42E-3
& 5.99E-3 & 6.05E-3
& 6.06E-3 & 2.08E-4
& 1.54E-4
\\
rate
& {---} & 0.93 & 0.05
& -0.01 & 0.00 & 2.43
& 0.22
\\
\hline

{$\varepsilon_0/2^7$}
& 2.34E-2 & 3.59E-3
& 3.04E-3 & 3.00E-3
& 3.03E-3 & 3.04E-3
& 9.87E-5
\\
rate
& {---} & 1.35 & 0.12
& 0.01 & -0.01 & 0.00
& 2.47
\\
\hline

{$\varepsilon_0/2^{8}$}
& 2.27E-2 & 2.90E-3
& 1.58E-3 & 1.56E-3
& 1.54E-3 & 1.56E-3
& 1.56E-3
\\
rate
& {---} & 1.49 & 0.44
& 0.01 & 0.01 & -0.01
& 0.00
\\
\hline

{$\varepsilon_0/2^{15}$}
& 2.26E-2 & 2.08E-3
& 1.82E-4 & 1.17E-5
& 7.24E-7 & 8.77E-8
& 9.19E-8
\\
rate
& {---} & 1.72 & 1.76
& 1.98 & 2.01 & 1.52
& -0.03
\\
\hline\hline

{$e^*_{\tau}(1)$}
& 1.21E-1 & 6.20E-2
& 2.48E-2 & 1.21E-2
& 6.06E-3 & 3.04E-3
& 1.56E-3
\\
rate
& {---} & 0.48 & 0.66
& 0.51 & 0.50 & 0.50
& 0.48
\\
\hline
\end{tabular}
\end{table}

Since the exact solution is not available, the reference solution is computed numerically by the exponential wave integrator (EWI) in \cite{BaoCai2014EWI} with a very small time step $\tau = \tau_e = 1 \times 10^{-6}$. Tables~\ref{tab:a=2} to~\ref{tab:a=-1} present the temporal errors under different $\eps$ and $\tau$ for cases in \eqref{nume_3_cases}, respectively, and we can draw the following conclusions:
\begin{itemize}
\item For well-prepared initial data $(\alpha= 2)$, the sAP-EWI \eqref{isAP-EWI} achieves second-order accuracy in time, which is uniformly for $\eps \in (0,1]$ (cf. Table~\ref{tab:a=2}).

\item For ill-prepared initial data $(\alpha =0)$, the sAP-EWI is second-order accurate in time when $\tau \lesssim \eps^2$ (cf. Table~\ref{tab:a=0} upper triangle) and $\eps \lesssim \tau$ (cf. Table~\ref{tab:a=0} lower triangle). The method achieves uniformly first-order convergence rate in time w.r.t. $\eps \in (0,1]$ (cf. Table~\ref{tab:a=0} last row).

\item For singular initial data $(\alpha =-1)$, the sAP-EWI is second-order accurate in time when $\tau \lesssim \eps^2$ (cf. Table~\ref{tab:a=-1} upper triangle) and $\eps \lesssim \tau^2$ (cf. Table~\ref{tab:a=-1} lower triangle). The method achieves uniformly 0.5-order convergence rate in time w.r.t. $\eps \in (0,1]$ (cf. Table~\ref{tab:a=-1} last row).
\end{itemize}
The numerical results confirm our estimates in Theorem~\ref{theorem:well}, \ref{theorem:ill} and~\ref{theorem:singular}.

% Long-time ============== alpha = 2 ============
\begin{figure}[ht!]
\centering
\includegraphics[width=10cm,height=7.9cm]{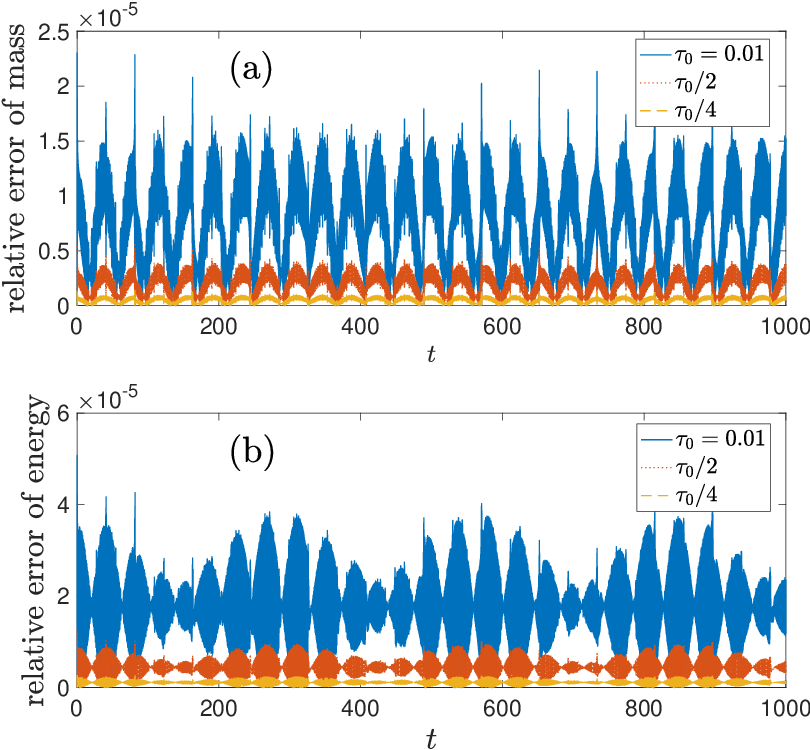}
\caption{Relative errors of (a) mass and (b) energy of the sAP-EWI for the NLSW under well-prepared initial data $\alpha = 2$ in \eqref{initial_data} with $\eps = 0.01$.}
\label{Fig:conservation_well}
\end{figure}

% Long-time ============== alpha = 0 ============
\begin{figure}[ht!]
\centering
\includegraphics[width=10cm,height=7.9cm]{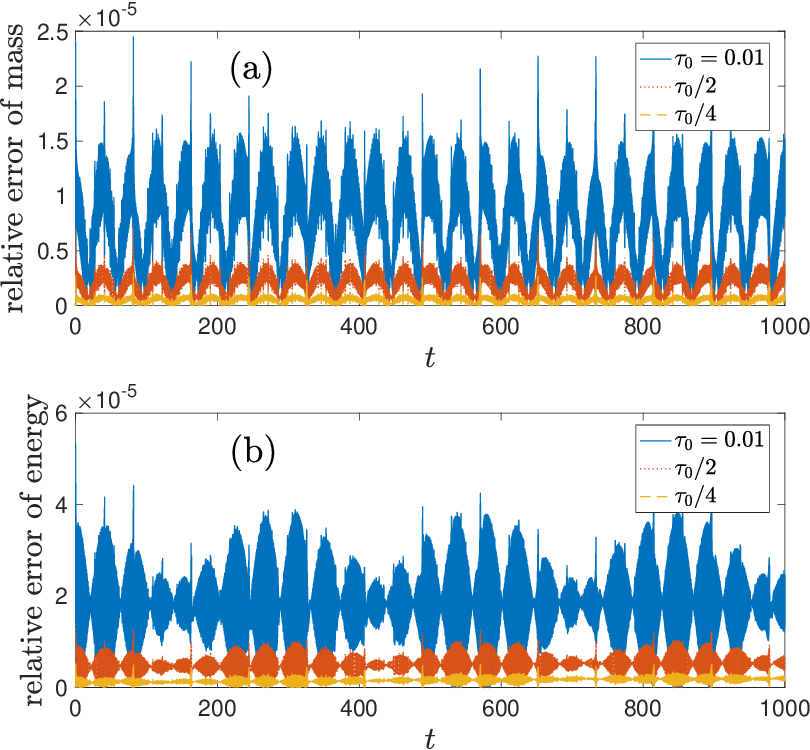}
\caption{Relative errors of (a) mass and (b) energy of the sAP-EWI for the NLSW under ill-prepared initial data $\alpha = 0$ in \eqref{initial_data} with $\eps = 0.01$.}
\label{Fig:conservation_ill}
\end{figure}

% Long-time ============== alpha = -1 ============
\begin{figure}[ht!]
\centering
\includegraphics[width=10cm,height=7.9cm]{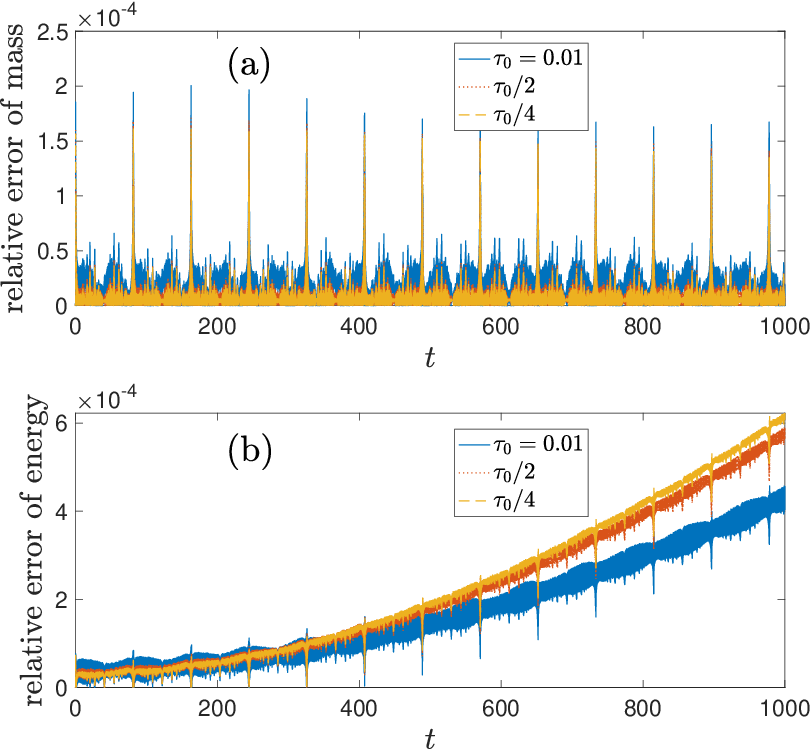}
\caption{Relative errors of (a) mass and (b) energy of the sAP-EWI for the NLSW under singular initial data $\alpha = -1$ in \eqref{initial_data} with $\eps = 0.01$.}
\label{Fig:conservation_singular}
\end{figure}

\subsection{Long-time performance}
Then we test the long-time performance of the sAP-EWI under initial data \eqref{nume_ini} with varying values of $\alpha$. We consider cases in \eqref{nume_3_cases} and compute relative errors of mass \eqref{mass} and energy \eqref{energy} up to the final time $T = 1000$. Figure~\ref{Fig:conservation_well} plots the relative errors of mass and energy with $\eps = 0.01$ under well-prepared initial data, i.e. $\alpha = 2$ in \eqref{initial_data}. Figure~\ref{Fig:conservation_ill} and~\ref{Fig:conservation_singular} plot the dynamics under ill-prepared initial data (i.e. $\alpha = 0$) and singular initial data (i.e. $\alpha = -1$) with the same setting, respectively.

From Figures~\ref{Fig:conservation_well} to~\ref{Fig:conservation_singular} and additional numerical experiments not reported here, we can clearly observe that the mass and energy are nearly conserved for very long time under both well-prepared ($\alpha=2$) and ill-prepared initial data ($\alpha=0$) cases, which is uniformly for $\eps \in (0,1]$ (cf. Figure~\ref{Fig:conservation_well} and~\ref{Fig:conservation_ill}). In addition, under singular initial data (cf. Figure~\ref{Fig:conservation_singular}), the mass is nearly conserved for very long time, while the relative error of energy exhibits a mild growth in time but still remains small. 

These results suggest that the proposed method provides robust long-time behaviors, though slowly accumulating energy errors under singular initial data. The rigorous analysis of the long-time near conservation property is left for our future work.

\subsection{Convergence rates from NLSW to NLS}
\begin{figure}[ht!]
\centering
\includegraphics[width=10cm,height=9.2cm]{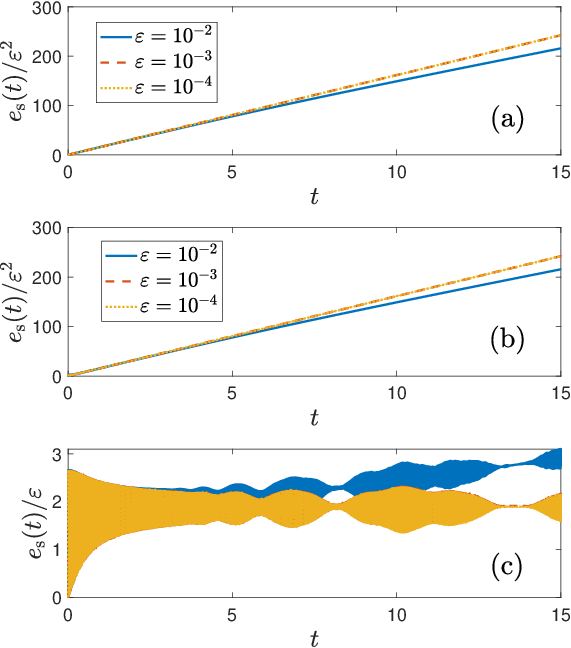}
\caption{Convergence of the NLSW \eqref{NLSW} to the limiting NLS \eqref{NLS} with different $\eps$ and varying $\alpha$ in \eqref{nume_3_cases}: (a) Case I. $\alpha=2$, (b) Case II. $\alpha=0$ and (c) Case III. $\alpha=-1$.}
\label{Fig:limiting}
\end{figure}

Now we apply the proposed sAP-EWI \eqref{isAP-EWI} to study numerically convergence rates from the NLSW \eqref{NLSW} to its limiting model NLS \eqref{NLS} under different $\eps$ and $\alpha$. The NLSW \eqref{NLSW} and the NLS \eqref{NLS} are solved numerically by the sAP-EWI \eqref{isAP-EWI} and  the sEWI method \eqref{AP}, respectively. Define the error function
\begin{align*}
e_{\mathrm s}(t) = \left\| \pe(\cdot,t) - \psi(\cdot,t) \right\|_{L^2}, \qquad t \ge 0.
\end{align*}
In computation, we choose initial data in \eqref{nume_ini} and a small time step $\tau = 1 \times 10^{-5}$. Figure~\ref{Fig:limiting} plots the errors $e_{\mathrm s}(t)$ with varying values of $\alpha$ in \eqref{nume_3_cases} for different $\eps$. We can draw the following conclusions:
\begin{itemize}
\item For well-prepared and ill-prepared initial data (i.e. $\alpha \ge 0$ in \eqref{initial_data}), the NLSW \eqref{NLSW} converges to the limiting NLS \eqref{NLS} quadratically with respect to $\eps$, i.e. (based on numerical results)
\begin{align*}
e_{\rm s}(t) \le (C_1 + C_2t) \eps^2, \qquad t\ge0,
\end{align*}
where $C_1, C_2 > 0$ are independent of $\eps$ and $\tau$ (cf. Figure~\ref{Fig:limiting} (a)-(b)).

\item For singular initial data (i.e. $-2 < \alpha < 0$ in \eqref{initial_data}), the NLSW \eqref{NLSW} converges to the limiting NLS \eqref{NLS} at a rate $\mathcal O(\eps^{2 + \alpha})$, i.e. (based on numerical results)
\begin{align*}
e_{\rm s}(t) \le (C_3 + C_4 t) \eps^{2+\alpha}, \qquad t \ge 0,
\end{align*}
where $C_3, C_4 > 0$ are independent of $\eps$ and $\tau$ (cf. Figure~\ref{Fig:limiting} (c)).
\end{itemize}

\section{Conclusion}\label{sec:conclusion}
A symmetric and asymptotic-preserving exponential wave integrator (sAP-EWI) was proposed and analyzed for solving the nonlinear Schr\"odinger equation with wave operator (NLSW) with a dimensionless parameter $0 < \eps \le 1$. The difficulty of the problem is that the solution of the NLSW is perturbed by the wave operator and oscillates in time at $\mathcal O(\eps^2)$ wavelength with amplitudes dependent on different types of initial data with a parameter 
$\alpha>-2$. For well-prepared initial data with $\alpha\ge2$, the scheme was proved to be uniformly second-order accurate in time. For ill-prepared and singular initial data with $0\le \alpha<2$ and $-2<\alpha<0$, respectively, 
 two independent error estimates were derived to yield a uniform convergence rate at $\mathcal O(\tau^{4/(4-\alpha)})$ and $\mathcal O(\tau^{1 + \alpha/2})$, respectively. In addition, we rigorously established the asymptotic-preserving property and demonstrated that as \(\varepsilon\to0\), the sAP-EWI converges to the symmetric EWI for the limiting nonlinear Schr\"odinger equation (NLS) at the rate \(O(\varepsilon^{2 + \min\{\alpha,0\}})\). Numerical results were reported to validate theoretical analysis and to show the favorable long-time performance of the scheme, as well as to study the convergence of the NLSW to its limiting NLS under different types of initial data.

\section*{Acknowledgments}
This work was partially supported by the Ministry of Education of Singapore under its AcRF Tier 1 funding grant A-8003584-00-00.

\bibliographystyle{amsplain}
\bibliography{references}

\end{document}